\documentclass[journal,10pt]{IEEEtran}
\usepackage[T1]{fontenc}
\usepackage{amsmath,amssymb,booktabs,microtype,tikz}
\usetikzlibrary{arrows.meta,positioning,calc,plotmarks}
\newcommand{\VertexRadius}{1.75pt}
\newcommand{\EndpointRadius}{2.65pt}

\tikzset{
  path edge/.style={black,line width=.85pt,line join=round,line cap=round},
  grid guide/.style={black!22,line width=.32pt},
  open endpoint/.style={draw=black,fill=white,line width=.9pt},
  open port/.style={draw=black,fill=white,line width=.65pt},
  cut line/.style={black!60,densely dashed,line width=.45pt},
  guide label/.style={font=\footnotesize,inner sep=2pt}
}

\usepackage[hidelinks]{hyperref}
\newtheorem{theorem}{Theorem}
\newtheorem{corollary}{Corollary}

\begin{document}
\title{Endpoint Information in Hamiltonian Paths\\on Rectangular Grids}
\author{Rethna Pulikkoonattu}
\maketitle
\setlength{\textfloatsep}{10pt plus 2pt minus 2pt}
\setlength{\abovedisplayskip}{5pt plus 2pt minus 1pt}
\setlength{\belowdisplayskip}{5pt plus 2pt minus 1pt}
\setlength{\jot}{2pt}
\begin{abstract}
How much does one end of a uniformly chosen Hamiltonian path reveal
about the other? We study rectangular grids of fixed height $m$
and increasing length $n$, ordering endpoints by column.
On three rows we give a closed formula for the total count and for every prescribed pair.
The endpoint coordinates measured from opposite ends converge to
independent copies of an explicit distribution, with total variation
error of order $n2^{-n/2}$. Mutual information has this order for
odd $n$ but is asymptotic to $(6/121)n^2 2^{-n/2}$ bits for even
$n$. The extra factor comes from a shared checkerboard event.
On four rows the endpoints instead stay within a bounded mean
distance of each other and share $\log_2 n+O(1)$ bits. We derive the
linear and quadratic prefactors of exponential decay for
odd widths through fifteen. At arbitrary width we classify the
possible information laws, including the limiting value
$\log_2 e-1$ bits at a spectral tie conditional on color. We certify the
width comparison with marked generating functions and finite
integer computations. A two-matrix criterion extends the parity
contrast to every width from three through nineteen and gives
the constant term for the even widths. For arbitrary width we
characterize a primitive component by its cut occupancies and
noncrossing connections. We classify the communication classes at every charge and
derive the leading asymptotics in each winding class of a
cylinder at every fixed width of at least three.
\end{abstract}

\section{Introduction}
\begin{figure}[b]
\centering
\begin{tikzpicture}[x=.64cm,y=.49cm,font=\footnotesize]
\begin{scope}[shift={(0,0)}]
\draw[grid guide,step=1] (0,0) grid (11,-2);
\node[anchor=west,black] at (-.2,.86) {$m=3$};
\node[anchor=east,black] at (11.2,.86) {$G=9$};
\draw[path edge] (1,-1)--(1,0)--(0,0)--(0,-1)--(0,-2)--(1,-2)--(2,-2)--(3,-2)--(4,-2)--(5,-2)--(6,-2)--(7,-2)--(8,-2)--(8,-1)--(7,-1)--(6,-1)--(5,-1)--(4,-1)--(3,-1)--(2,-1)--(2,0)--(3,0)--(4,0)--(5,0)--(6,0)--(7,0)--(8,0)--(9,0)--(10,0)--(11,0)--(11,-1)--(11,-2)--(10,-2)--(9,-2)--(9,-1)--(10,-1);
\fill[black] (1,-1) circle (\VertexRadius);
\fill[black] (1,0) circle (\VertexRadius);
\fill[black] (0,0) circle (\VertexRadius);
\fill[black] (0,-1) circle (\VertexRadius);
\fill[black] (0,-2) circle (\VertexRadius);
\fill[black] (1,-2) circle (\VertexRadius);
\fill[black] (2,-2) circle (\VertexRadius);
\fill[black] (3,-2) circle (\VertexRadius);
\fill[black] (4,-2) circle (\VertexRadius);
\fill[black] (5,-2) circle (\VertexRadius);
\fill[black] (6,-2) circle (\VertexRadius);
\fill[black] (7,-2) circle (\VertexRadius);
\fill[black] (8,-2) circle (\VertexRadius);
\fill[black] (8,-1) circle (\VertexRadius);
\fill[black] (7,-1) circle (\VertexRadius);
\fill[black] (6,-1) circle (\VertexRadius);
\fill[black] (5,-1) circle (\VertexRadius);
\fill[black] (4,-1) circle (\VertexRadius);
\fill[black] (3,-1) circle (\VertexRadius);
\fill[black] (2,-1) circle (\VertexRadius);
\fill[black] (2,0) circle (\VertexRadius);
\fill[black] (3,0) circle (\VertexRadius);
\fill[black] (4,0) circle (\VertexRadius);
\fill[black] (5,0) circle (\VertexRadius);
\fill[black] (6,0) circle (\VertexRadius);
\fill[black] (7,0) circle (\VertexRadius);
\fill[black] (8,0) circle (\VertexRadius);
\fill[black] (9,0) circle (\VertexRadius);
\fill[black] (10,0) circle (\VertexRadius);
\fill[black] (11,0) circle (\VertexRadius);
\fill[black] (11,-1) circle (\VertexRadius);
\fill[black] (11,-2) circle (\VertexRadius);
\fill[black] (10,-2) circle (\VertexRadius);
\fill[black] (9,-2) circle (\VertexRadius);
\fill[black] (9,-1) circle (\VertexRadius);
\fill[black] (10,-1) circle (\VertexRadius);
\draw[open endpoint] (1,-1) circle (\EndpointRadius);
\draw[open endpoint] (10,-1) circle (\EndpointRadius);
\end{scope}
\begin{scope}[shift={(0,-4.4)}]
\draw[grid guide,step=1] (0,0) grid (11,-3);
\node[anchor=west,black] at (-.2,.86) {$m=4$};
\node[anchor=east,black] at (11.2,.86) {$G=1$};
\draw[path edge] (5,-1)--(4,-1)--(4,-2)--(4,-3)--(3,-3)--(3,-2)--(3,-1)--(2,-1)--(2,-2)--(2,-3)--(1,-3)--(0,-3)--(0,-2)--(1,-2)--(1,-1)--(0,-1)--(0,0)--(1,0)--(2,0)--(3,0)--(4,0)--(5,0)--(6,0)--(7,0)--(8,0)--(9,0)--(10,0)--(11,0)--(11,-1)--(11,-2)--(11,-3)--(10,-3)--(9,-3)--(9,-2)--(10,-2)--(10,-1)--(9,-1)--(8,-1)--(8,-2)--(8,-3)--(7,-3)--(6,-3)--(5,-3)--(5,-2)--(6,-2)--(7,-2)--(7,-1)--(6,-1);
\fill[black] (5,-1) circle (\VertexRadius);
\fill[black] (4,-1) circle (\VertexRadius);
\fill[black] (4,-2) circle (\VertexRadius);
\fill[black] (4,-3) circle (\VertexRadius);
\fill[black] (3,-3) circle (\VertexRadius);
\fill[black] (3,-2) circle (\VertexRadius);
\fill[black] (3,-1) circle (\VertexRadius);
\fill[black] (2,-1) circle (\VertexRadius);
\fill[black] (2,-2) circle (\VertexRadius);
\fill[black] (2,-3) circle (\VertexRadius);
\fill[black] (1,-3) circle (\VertexRadius);
\fill[black] (0,-3) circle (\VertexRadius);
\fill[black] (0,-2) circle (\VertexRadius);
\fill[black] (1,-2) circle (\VertexRadius);
\fill[black] (1,-1) circle (\VertexRadius);
\fill[black] (0,-1) circle (\VertexRadius);
\fill[black] (0,0) circle (\VertexRadius);
\fill[black] (1,0) circle (\VertexRadius);
\fill[black] (2,0) circle (\VertexRadius);
\fill[black] (3,0) circle (\VertexRadius);
\fill[black] (4,0) circle (\VertexRadius);
\fill[black] (5,0) circle (\VertexRadius);
\fill[black] (6,0) circle (\VertexRadius);
\fill[black] (7,0) circle (\VertexRadius);
\fill[black] (8,0) circle (\VertexRadius);
\fill[black] (9,0) circle (\VertexRadius);
\fill[black] (10,0) circle (\VertexRadius);
\fill[black] (11,0) circle (\VertexRadius);
\fill[black] (11,-1) circle (\VertexRadius);
\fill[black] (11,-2) circle (\VertexRadius);
\fill[black] (11,-3) circle (\VertexRadius);
\fill[black] (10,-3) circle (\VertexRadius);
\fill[black] (9,-3) circle (\VertexRadius);
\fill[black] (9,-2) circle (\VertexRadius);
\fill[black] (10,-2) circle (\VertexRadius);
\fill[black] (10,-1) circle (\VertexRadius);
\fill[black] (9,-1) circle (\VertexRadius);
\fill[black] (8,-1) circle (\VertexRadius);
\fill[black] (8,-2) circle (\VertexRadius);
\fill[black] (8,-3) circle (\VertexRadius);
\fill[black] (7,-3) circle (\VertexRadius);
\fill[black] (6,-3) circle (\VertexRadius);
\fill[black] (5,-3) circle (\VertexRadius);
\fill[black] (5,-2) circle (\VertexRadius);
\fill[black] (6,-2) circle (\VertexRadius);
\fill[black] (7,-2) circle (\VertexRadius);
\fill[black] (7,-1) circle (\VertexRadius);
\fill[black] (6,-1) circle (\VertexRadius);
\draw[open endpoint] (5,-1) circle (\EndpointRadius);
\draw[open endpoint] (6,-1) circle (\EndpointRadius);
\end{scope}
\end{tikzpicture}
\caption{Two exact path examples on twelve columns. Open circles mark
endpoints. The upper pair admits $1\,022$ paths and the lower pair
$5\,376$. These examples illustrate the gap $G$. The probability
bounds are proved in Theorem~\ref{thm:gap}.}
\label{fig:paths}
\end{figure}
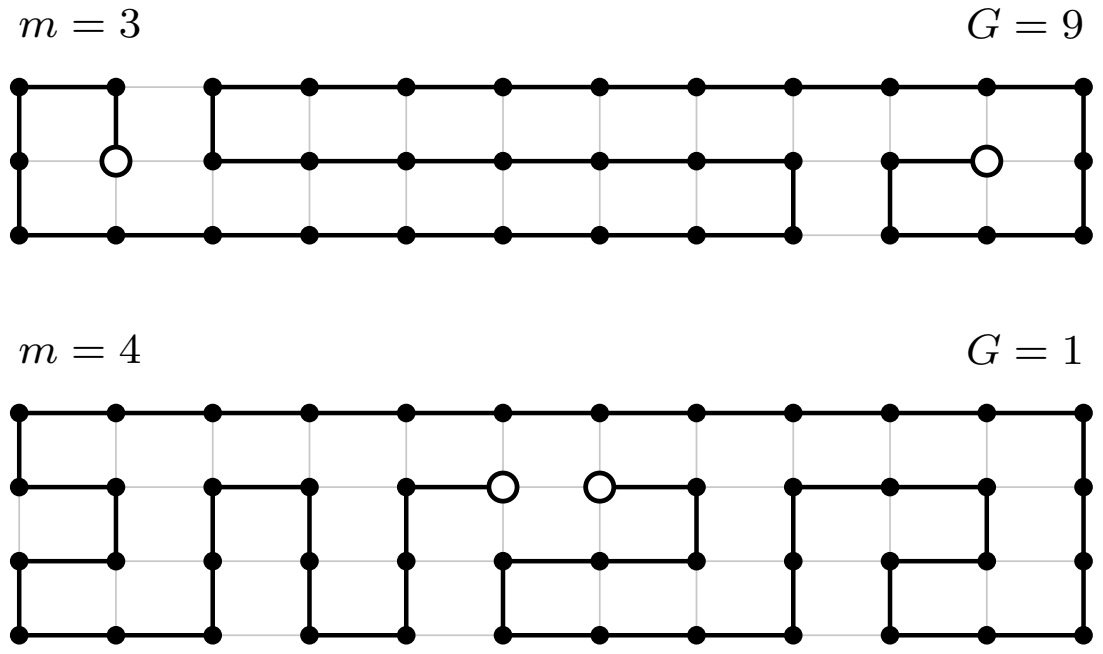

\IEEEPARstart{A}{ path} that visits every vertex exactly once
has two endpoints. Knowing one may leave the other almost unconstrained,
or it may locate the other to within a few columns. The two paths
in Fig.~\ref{fig:paths} illustrate these possibilities. We quantify
the difference by computing probabilities under the uniform law
on undirected Hamiltonian paths.

Let $R(m,n)$ have vertices $(i,a)$ with $1\le i\le m$ and
$1\le a\le n$, adjacent at Manhattan distance one. We use labels
$s=i+m(a-1)$. We count an edge set once, identifying reverse
traversals but keeping reflected paths distinct unless their edge
sets coincide. In particular, the endpoint with smaller label
comes first. Let $G$ be their absolute column difference.
The width is $m$ throughout the analysis.

Our first calculation resolves the dependence on individual
endpoint rows and columns for three rows. The formula separates
into a product and explicit corrections. This makes it possible
to track dependence even when the leading term is independent.
We then count paths while recording endpoint separation on
three, four, and five rows. The factorization of each generating
function determines whether a typical path has a long or short
interval between its endpoints. The distinction has a direct
coding consequence. At width four, knowledge of the first
endpoint saves essentially the entire column index of the second.
At width three, the saving tends to zero exponentially.

\section{Related Work}
\label{sec:related}
Three questions about the same rectangle have different answers.
For a prescribed pair, the existence problem asks whether its count is
positive. Itai, Papadimitriou, and Szwarcfiter~\cite{ips} characterized
these pairs by a checkerboard condition and three geometric obstructions.
Their NP-completeness result concerns the larger class of general grid
graphs, where vertices may be absent. For a pair of corners, Collins and
Krompart~\cite{collins} obtained generating functions through width five.
In particular, for $n\geq 2$, fixing one left corner of a three-row strip
and either right corner gives $2^{n-2}$ paths.

Stoyan and Strehl~\cite{stoyan} studied noncrossing connectivity
states for rectangular Hamiltonian circuits.
Summing over unordered pairs gives a third quantity. Faase studied
spanning subgraphs of Cartesian products~\cite{faase} and tabulated
recurrences for Hamiltonian paths~\cite{faasetable}. Kloczkowski and
Jernigan~\cite{klocz} used connectivity states with up to two chain
ends to enumerate compact walks on square lattices. The totals for
widths three through five are tabulated in
\cite{oeis3,oeis4,oeis5}. For example, $485\,822$ on $R(3,16)$ is
a published benchmark~\cite{oeis3}. The count $1\,013\,346\,943\,033$
on the $10\times10$ square between the two corners of one side is
also tabulated~\cite{oeissquare}.

An endpoint distribution requires the individual counts before summation.
For instance, on $R(3,16)$ a uniformly sampled path assigns a pair of
opposite corners probability $16\,384/485\,822$. Uniform sampling among
feasible pairs assigns that pair probability $1/344$. Endpoint interactions
also arise in polymer models. Jacobsen~\cite{jacobsen} studied them by
Monte Carlo sampling on three-dimensional cubic lattices. Here the width
stays fixed as the strip length grows, and the endpoint probabilities
come from exact path counts.

For 2-factors, {\DJ}oki{\'c}, Doroslova{\v c}ki, and
Bodro{\v z}a-Panti{\'c}~\cite{twosector} classified components
using the difference between vacant positions of the two parities.
We use this invariant with additional noncrossing connections
and forbid premature cycles. For thick grid cylinders,
Bodro{\v z}a-Panti{\'c} and coauthors conjectured asymptotic
formulas for noncontractible~\cite{cylone} and
contractible~\cite{cyltwo} Hamiltonian cycles. Their parameter
$m$ counts one fewer than our number of rows.

\section{How many paths are there?}
\label{sec:totals}

Write $H_m(n)$ for the number with both ends free and
$N_{s,t}$ for the number joining labels $s,t$. For $mn>1$,
\[
 H_m(n)=\sum_{s<t}N_{s,t}.
\]
On $R(3,16)$ exactly 344 terms are positive. Their sum is
$485\,822$, of which $16\,384$ join labels 1 and 48.
Distinguishing the two directions gives $971\,644$ traversals.
Table~\ref{tab:totals} gives further totals, computed by
the unmarked transfer of Section~\ref{sec:aggregate}.

\begin{table}[t]
\caption{Hamiltonian paths with both endpoints free}
\label{tab:totals}
\centering\footnotesize
\setlength{\tabcolsep}{4pt}
\begin{tabular*}{\columnwidth}{@{\extracolsep{\fill}}rrrrr@{}}
\toprule
$m$ & $n=4$ & $n=6$ & $n=8$ & $n=10$\\
\midrule
2 &14&32&58&92\\
3 &62&336&1\,578&6\,902\\
4 &276&3\,610&38\,984&375\,122\\
5 &1\,006&26\,996&602\,804&12\,287\,118\\
6 &3\,610&229\,348&12\,071\,462&572\,479\,244\\
7 &12\,010&1\,620\,034&175\,905\,310&17\,198\,428\,572\\
8 &38\,984&12\,071\,462&3\,023\,313\,284&682\,958\,971\,778\\
\bottomrule
\end{tabular*}
\end{table}

For one row $H_1(n)=1$. For two rows $H_2(n)=n^2-n+2$
when $n\ge2$ (Section~\ref{sec:ladder}). The next width
already exhibits exponential growth. We recover the formula recorded in~\cite{oeis3}.

\begin{corollary}\label{cor:three}
We have $H_3(1)=1$, $H_3(2)=8$. For $n\ge3$ and
$k=\lfloor n/2\rfloor$,
\[
 H_3(n)=\frac{121}{16}2^n-2-
 \frac{2^k}{4}
 \begin{cases}
 16k+25,&n=2k,\\
 31k+46,&n=2k+1.
 \end{cases}
\]
\end{corollary}
\begin{IEEEproof}
Section~\ref{sec:aggregate} gives the series with coefficients
$H_3(n)$ at $z^{n-1}$. Its numerator has degree at most seven
over $(1-2z)(1-z)(1-2z^2)^2$. Hence with $E$ the forward
shift, $(E-2)(E-1)(E^2-2)^2 H_3(n)=0$ for $n\ge3$.
The displayed expression satisfies the same recurrence.
In particular, on either parity the first application of
$E^2-2$ to the correction term leaves a constant times $2^k$
and the second gives zero. The six values for $3\le n\le8$
agree with the transfer, namely $20,62,132,336,688,1578$.
\end{IEEEproof}

\section{Exact counts for arbitrary endpoints in three rows}
\label{sec:strip}

Let $N$ count Hamiltonian paths in $R(3,n)$ from row $i$ of
column $a$ to row $j$ of column $b$, with distinct endpoints and
$a\le b$. Write $\ell=a-1$, $r=n-b$, and $g=b-a$.
Thus $\ell$ and $r$ count columns outside the endpoint interval,
while $g-1$ counts intervening columns when $g>0$.
We derive a formula with a bounded number of shifts and arithmetic operations
even as $n$ grows. Bit costs still depend on $n$.

\subsection{Boundary data}

Use $T,M,B$ for the top, middle, and bottom rows. At a cut just
after a tail of $d$ columns containing neither endpoint, define
\begin{align}
 e_d&=\mathbf{1}_{d=0},\qquad
 b_d=2^{d/2-1}\mathbf{1}_{d>0,\ d\text{ even}},\nonumber\\
 c_d&=2^{(d-1)/2}\mathbf{1}_{d\text{ odd}}.
 \label{eq:striptail}
\end{align}
These are, respectively, the counts for an empty cut, for
\emph{each} of the pairs $TM,MB$, and for $TB$.
Indeed, in a nonempty tail, degree parity requires an even number of
crossings. Zero would isolate the tail, so exactly two cross, joined
by a single path in the tail. The first column gives $TB$. Each
subsequent column sends $TB$ to either $TM$ or $MB$ and sends
each of these to $TB$, uniquely for each choice. To verify this,
the two incoming and two outgoing edges leave room for just one
vertical edge. Joining the two incoming ends would close a cycle.
This proves \eqref{eq:striptail} by induction, from either end.

For $g>0$, process the endpoint column following the tail.
There are now one or three crossings. Write $T,M,B$ also for
single-crossing states, and $T^*,M^*,B^*$ for three-crossing
states, with the letter indicating which edge leads to the endpoint.
The other two edges are joined on the processed side.
Let $P(d,i)$ be the six counts in this order. With
$(e,b',c)=(e_d,b_d,c_d)$, they are
\begin{equation}
\label{eq:stripprofile}
\begin{array}{c|ccc|ccc}
i & T&M&B&T^*&M^*&B^*\\ \hline
1 &0&c&e+2b'&e+b'&0&0\\
2 &c&0&c&0&c&0\\
3 &e+2b'&c&0&0&0&e+b'
\end{array}
\end{equation}
For a top endpoint and incoming pattern empty, $TM$, $MB$,
or $TB$, the allowed outputs are, respectively,
$\{T^*,B\}$, $\{B\}$, $\{T^*,B\}$, and $\{M\}$.
For a middle endpoint only the input $TB$ works, giving
$M^*,T$, or $B$. These lists follow by selecting neither, either,
or both vertical edges and filling each vertex's remaining degree
with at most one outgoing edge, discarding closed components.
Vertical reflection supplies the bottom case.

\begin{figure}[t]
\centering
\begin{tikzpicture}[x=0.80cm,y=0.68cm,font=\footnotesize,
 route/.style={path edge},
 cut/.style={cut line}]
\foreach \offset/\letter in {0/T,5/M}{
 \begin{scope}[shift={(\offset,0)}]
 \draw[cut] (0,-1.35)--(0,1.35);
 \node[black] at (-0.85,1.85) {$M^*$};
 \node[black] at (0.85,1.85) {$\letter^*$};
 \draw[route] (0,1)--(-1,1) arc[start angle=90,end angle=270,
   x radius=0.68,y radius=1]--(0,-1);
 \draw[route] (-0.82,0)--(0,0);
 \draw[open endpoint] (-0.82,0) circle (\EndpointRadius);
 \node[below=2pt,black] at (-0.82,0) {$s$};
 \end{scope}
}
\draw[route] (0,1)--(1.18,1);
\draw[open endpoint] (1.18,1) circle (\EndpointRadius);
\node[right=2pt,black] at (1.18,1) {$t$};
\draw[route] (0,0)--(0.95,0) arc[start angle=90,end angle=-90,
 x radius=0.5,y radius=0.5]--(0,-1);
\draw[route,black] (5,1)--(6,1) arc[start angle=90,end angle=-90,
 x radius=0.68,y radius=1]--(5,-1);
\draw[route] (5,0)--(5.82,0);
\draw[open endpoint] (5.82,0) circle (\EndpointRadius);
\node[below=2pt,black] at (5.82,0) {$t$};
\node[black] at (0,-1.72) {One spanning path};
\node[black] at (5,-1.72) {Separate cycle};
\end{tikzpicture}
\caption{Gluing three crossings at a vertical cut. Curves represent
connections in the two processed regions. Different starred rows
join all pieces (left). Equal starred rows close a cycle (right).}
\label{fig:stripglue}
\end{figure}
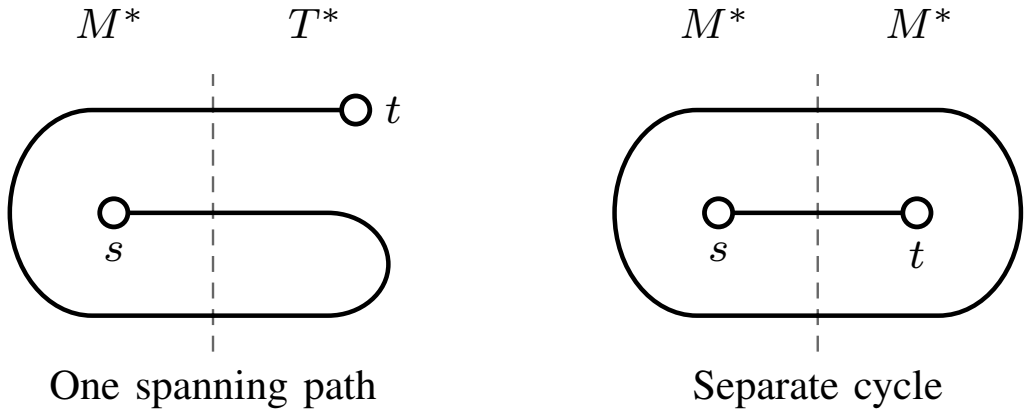

\subsection{A product formula and its short-distance corrections}

Put $x=P(\ell,i)$ and $y=P(r,j)$. For a profile $x$ write
\begin{align*}
 A_x&=x_T+x_{T^*}, & B_x&=x_B+x_{B^*}, & Z_x&=x_{M^*},\\
 H_x&=A_x+B_x+2Z_x, & D_x&=A_x-B_x.
\end{align*}
Use the same definitions for $y$.

\begin{theorem}
For $g\ge2$, the exact count is
\begin{equation}
 N=2^{g-3}H_xH_y-2Z_xZ_y
 -\tfrac12\mathbf{1}_{g=2}D_xD_y.
 \label{eq:stripfactor}
\end{equation}
For $g=1$, with $u,v\in\{T,M,B\}$, it is
\begin{equation}
 N=\sum_u x_u y_u+\sum_{u\ne v}x_{u^*}y_{v^*}.
 \label{eq:stripone}
\end{equation}
For $g=0$, the two possible row separations give
\begin{equation}
\label{eq:stripzero}
\begin{aligned}
 |i-j|=1:\quad N&=c_\ell(e_r+b_r)+c_r(e_\ell+b_\ell),\\
 |i-j|=2:\quad N&=e_\ell e_r+2(b_\ell e_r+e_\ell b_r+b_\ell b_r).
\end{aligned}
\end{equation}
\end{theorem}

\begin{IEEEproof}
To glue two profiles, single crossings must match in row.
For triples, identical starred rows close a separate cycle, while
distinct rows join all pieces in one path (Fig.~\ref{fig:stripglue}). This proves
\eqref{eq:stripone}. Denote its bilinear expression by $J(x,y)$.

Every intervening column acts by the same linear map $L$.
The complete transition list, with unit multiplicities, is
\begin{equation*}
\begin{array}{c|l}
\text{input}&\text{possible outputs}\\ \hline
T,T^*&B,T^*\\
B,B^*&T,B^*\\
M&\varnothing\\
M^*&T,B,M^*
\end{array}
\end{equation*}
In the first line, input $T$ requires both vertical edges or only
the lower one. Input $T^*$ requires only the upper edge or neither,
since the lower edge would close a cycle. Reflection gives the
second line. A single middle arrival cannot supply both outer
vertices. With $M^*$, either vertical edge joins distinct pieces,
and using neither passes the three crossings straight through.

Hence $N=J(L^{g-1}x,y)$. After one step the single top and bottom
counts are $B_x+Z_x,A_x+Z_x$, the single middle count vanishes,
and the starred counts are $A_x,Z_x,B_x$. Substitution gives
\eqref{eq:stripfactor} for $g=2$. In particular
$A_{Lx}=B_{Lx}=H_x-Z_x$, $H_{Lx}=2H_x$, and $Z_{Lx}=Z_x$.
Applying the $g=2$ expression to $L^{g-2}x$ proves the remaining
cases. Thus two intervening columns erase the top--bottom
imbalance, while the middle starred component persists.

Finally, for coincident columns, contract each nonempty tail to
an edge linking its two rows. Together with any vertical edges
in the endpoint column these must form a path on three vertices
with ends $i,j$. For adjacent ends one edge must be $TB$ and the
other the appropriate adjacent pair. For outer ends the required
edges are $TM$ and $MB$ in either order, with any edge absent from
the tails supplied vertically. This gives \eqref{eq:stripzero}.
\end{IEEEproof}

For example, two outer endpoints in opposite end columns give
$H_x=H_y=2$ and $D_x=D_y=Z_x=Z_y=0$. The count is therefore
$2^{n-2}$ for $n\ge3$, and \eqref{eq:stripone} gives one for $n=2$.
For $g\ge3$, the only correction to the product occurs when
\emph{both} endpoints are middle vertices at odd tail depths.

\subsection{Which endpoint pairs carry the most paths?}

\begin{figure}[t]
\centering
\begin{tikzpicture}[x=.445cm,y=.445cm,font=\footnotesize]
\draw[grid guide,step=1] (0,0) grid (15,2);
\foreach \x in {0,...,15}{
  \foreach \y in {0,1,2}{
    \fill (\x,\y) circle (\VertexRadius);
  }
}
\foreach \x/\a/\b in {0/1/3,15/46/48}{
  \foreach \y in {0,2}{\draw[open endpoint] (\x,\y) circle (\EndpointRadius);}
  \node[above=2pt] at (\x,2) {$\a$};
  \node[below=2pt] at (\x,0) {$\b$};
}
\foreach \x in {1,14}{
  \node[open endpoint,rectangle,minimum size=5.2pt,inner sep=0pt] at (\x,1) {};
}
\node[above=2pt] at (7.5,2) {$3\times16$};
\end{tikzpicture}
\caption{Choose one marked vertex at each end. The two squares
(labels 5 and 44) give $16\,382$ paths together. Each of the
other eight choices gives $16\,384$. Every pair outside these
nine gives at most $8\,192$.}
\label{fig:largest}
\end{figure}
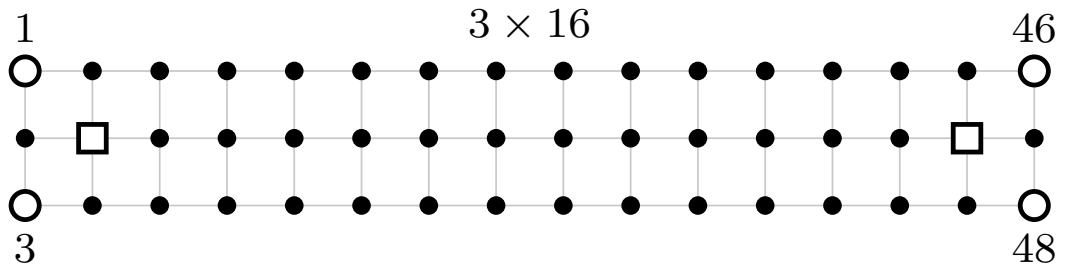

\begin{corollary}\label{cor:largest}
For $n\ge6$ put $K=2^{n-2}$. On the left select the two
corners and the middle vertex in column 2. On the right
select their reflections in the vertical midline. Among the
nine pairs obtained by choosing one vertex on each side
(Fig.~\ref{fig:largest}),
eight have count $K$. The middle-to-middle pair has count
$K-2$. Every other pair has count at most $K/2$, and this
bound is attained.
\end{corollary}
\begin{IEEEproof}
Divide $H_x$ by $2^{d+1}$ for tail depth $d$. At depth
zero the ratio is one for an outer row and zero otherwise.
For positive even $d$ only the outer rows contribute, with
ratio $3\cdot 2^{-d/2-2}$. For odd $d$ only the middle row
contributes, with ratio $2^{(1-d)/2}$. Thus the selected
vertices have ratio one, and all others have ratio at most
one half. For $g\ge2$ the product term in
\eqref{eq:stripfactor} divided by $K$ is exactly the product
of the ratios. A nonzero $D_xD_y$ requires two positive
even depths, with both ratios at most $3/8$ and
$|D_x|=H_x/3$, $|D_y|=H_y/3$. Even the largest resulting
fraction $(3/8)^2(1+1/9)$ is below one half.
For the nine selected pairs $g\ge3$, and the only correction
is the subtraction of two for the two middle rows.
A middle vertex at depth three paired with an opposite corner
attains $K/2$.

For $g=1$ the three single entries have Euclidean norm at
most $2^{d/2}$, and the starred entries sum to at most
$2^{d/2}$, directly from the profile. Cauchy--Schwarz in
\eqref{eq:stripone} gives $N\le2\cdot2^{(n-2)/2}\le K/2$.
For $g=0$, \eqref{eq:stripzero} gives
$N\le2^{(n-1)/2}\le K/2$.
\end{IEEEproof}

Thus the most likely nine pairs have combined probability
$(9K-2)/H_3(n)$, tending to $36/121$. In particular,
the min-entropy of the unordered pair, defined as minus
the binary logarithm of its largest probability, tends to
$\log_2(121/4)$ bits.

\section{The information in two endpoints}
\label{sec:info}

Choose one undirected Hamiltonian path uniformly. Order its
endpoints by column and break ties by row, from top to bottom.
Write $X=(\ell,i)$ and $Y=(r,j)$ for their coordinates measured
from their respective ends of the strip. These coordinates preserve
all the information in each ordered endpoint. Logs, entropies
$\mathsf H$, and relative entropies $\mathsf D$ are in bits.
Let $P_n$ be the joint law on three rows and set
$\epsilon_n=n2^{-n/2}$. Define a weight on depth and row by
\begin{equation}
 w(d,i)=
 \begin{cases}
 1 & d=0,\ i\ne2,\\
 (3/4)2^{-h}& d=2h,\ h\ge1,\ i\ne2,\\
 2^{-h}& d=2h+1,\ h\ge0,\ i=2,\\
 0&\text{otherwise}.
 \end{cases}
 \label{eq:weight}
\end{equation}
Its sum is $W=2+3/2+2=11/2$. Write $q=w/W$.

\begin{theorem}[Localization and parity]
\label{thm:info}
On $R(3,n)$ the number of unoriented paths satisfies
\[
 H_3(n)=\frac{121}{16}\,2^n(1+O(\epsilon_n)).
\]
The total variation distance from $P_n$ to $q\otimes q$ is
$\Theta(\epsilon_n)$. The mutual information satisfies
\begin{equation}
 I(X;Y)=
 \begin{cases}
 \Theta(n2^{-n/2})& n\text{ odd},\\
 (6/121+o(1))\,n^2 2^{-n/2}& n\text{ even}.
 \end{cases}
 \label{eq:mi}
\end{equation}
\end{theorem}

The parity effect comes from a rare shared bit. When $n$ is
even, either endpoint alone reveals whether the smaller vertex
label is even. The probability of this event goes to zero,
but its entropy dominates the residual dependence.

\begin{IEEEproof}
\emph{Product approximation.}
Equation~\eqref{eq:stripprofile} gives
$H_{P(d,i)}=2^{d+1}w(d,i)$. Extend $N$ by zero to all invalid
ordered pairs. On $\ell+r\le n-3$, \eqref{eq:stripfactor} gives
\begin{equation}
 |N-2^{n-2}w(X)w(Y)|\le C2^{(\ell+r)/2},
 \label{eq:err}
\end{equation}
where $C$ is an absolute constant, since each profile entry
is $O(2^{d/2})$. For $\ell+r=n-2,n-1$ both terms obey this bound
individually by \eqref{eq:stripone}--\eqref{eq:stripzero}.
There are at most $9(u+1)$ pairs at $\ell+r=u$. Summing the
bound through $u=n-1$ costs $O(n2^{n/2})$. Beyond that range
only the product contributes, at most
$C2^n\sum_{u\ge n}(u+1)2^{-u/2}=O(n2^{n/2})$.
Normalization proves the count and the upper bound in total
variation. For the lower bound, at $u=n$ there are $n+1$
depth pairs, each with product probability at least a constant
times $2^{-n/2}$ after summing over rows. None is possible.

\emph{Exceptional pairs.}
Let $E$ denote the event that the smaller label $s$ is even.
By checkerboard parity, $E$ is impossible for odd $n$.
For even $n=2k$ the larger label $t$ then has to be odd.
Consequently the indicators of $w(X)=0$ and $w(Y)=0$ coincide
with $\mathbf 1_E$ for either parity. For $g\ge2$ the corresponding
profiles have only the single middle entry possibly nonzero,
so \eqref{eq:stripfactor} vanishes. For $g=0$ exactly one
adjacent row pair per column contributes to $E$. In
\eqref{eq:stripzero} one depth is odd and the other even.
The two boundary columns each give $2^{k-1}$, and the
$2k-2$ interior columns each give $2^{k-2}$. For $g=1$,
\eqref{eq:stripone} leaves only the $k-1$ odd--odd depth
pairs with both rows outer. Each has four choices of rows
and count $2^{k-2}$ per choice. Thus
\begin{align}
 H_3(2k)\Pr(E)&=(3k-1)2^{k-1},\label{eq:bad}\\
 p:=\Pr(E)&\sim (12/121)\epsilon_n\quad(n\text{ even}).\nonumber
\end{align}

\emph{Upper bounds on dependence.}
Let $P^+$ be the law conditional on $E^c$ and $Q=q\otimes q$.
Then $\|P^+-Q\|_1=O(\epsilon_n)$ and $P^+/Q$ is bounded
on the support of $Q$. Indeed for positive weights,
$w(X)w(Y)\ge c2^{-(\ell+r)/2}$ for a fixed $c>0$, so
\eqref{eq:err} and $\ell+r\le n-1$ give the ratio bound.
The chain rule for relative entropy and $\ln z\le z-1$ give
\begin{align*}
 I_{P^+}(X;Y)&\le\mathsf D(P^+\|Q)\\
 &\le(\log_2 e)\sum_{Q>0}(P^+-Q)^2/Q
 =O(\epsilon_n).
\end{align*}
For even $n$, since both variables determine $\mathbf1_E$,
\[
 I(X;Y)=h_2(p)+(1-p)I_{P^+}(X;Y)+p I(X;Y\mid E),
\]
where $h_2$ is binary entropy and the last conditional information
is at most $\log_2(3n)$. Now $h_2(p)\sim pn/2$, proving
the even case.

\emph{Odd lengths.}
Let $M$ be the product of the actual marginals and $S$ the
support of $P_n$. Conditioning $M$ on $S$ gives
$I(X;Y)=\mathsf D(P_n\|M)\ge-\log_2 M(S)$.
For even $d$ in $[n/3,2n/3]$, the marginal probability of
$(d,1)$ at either end is at least $c'2^{-d/2}$: fix the
other endpoint at depth zero in row one and apply
\eqref{eq:stripfactor}. Restrict to $d\ge n/3+1$ and pair each such $d$ with the even depth
$n+1-d$ at the other end, where the same estimate holds
for large $n$. These disjoint pairs are outside $S$, so
$1-M(S)=\Omega(\epsilon_n)$. This proves the lower bound.
\end{IEEEproof}

The entropy of one endpoint tends to
\[
 \mathsf H(q)=\log_2 W+
 \frac{2+(3/2)(1+\log_2(8/3))}{W}.
\]
Indeed $P^+$ has marginals bounded by a constant times $q$,
so the geometric tails permit termwise passage to the limit
in entropy. The exceptional part costs at most
$h_2(p)+p\log_2(3n)=o(1)$ bits. Thus revealing both endpoints
of a uniform path saves only $2\mathsf H(q)+o(1)$ bits in
its ideal description length, even though there are quadratically
many feasible pairs.

\begin{figure}[t]
\centering
\begin{tikzpicture}[x=.17cm,y=.64cm,font=\footnotesize]
\foreach \v in {0,...,6}{
 \draw[black!22] (8,-\v)--(49,-\v);
 \node[left,black] at (8,-\v) {$10^{-\v}$};
}
\foreach \n in {8,16,24,32,40,48}{
 \node[below,black] at (\n,-6.18) {\n};
}
\node[below,black] at (28.5,-6.8) {Length $n$};
\node[above right,black] at (8,.08) {Mutual information (bits)};
\draw[black,thick] plot[mark=*,mark size=1.45pt] coordinates {(8,-0.255865) (10,-0.433956) (12,-0.624958) (14,-0.826773) (16,-1.037935) (18,-1.257224) (20,-1.483564) (22,-1.716011) (24,-1.953740) (26,-2.196049) (28,-2.442341) (30,-2.692116) (32,-2.944954) (34,-3.200502) (36,-3.458462) (38,-3.718583) (40,-3.980652) (42,-4.244483) (44,-4.509919) (46,-4.776822) (48,-5.045071)};
\draw[black,dashed,thick] plot[mark=square,mark options={fill=white,solid},mark size=1.45pt] coordinates {(9,-0.970853) (11,-1.169918) (13,-1.378689) (15,-1.597076) (17,-1.824422) (19,-2.059786) (21,-2.302148) (23,-2.550527) (25,-2.804036) (27,-3.061911) (29,-3.323506) (31,-3.588284) (33,-3.855800) (35,-4.125687) (37,-4.397642) (39,-4.671413) (41,-4.946789) (43,-5.223594) (45,-5.501678) (47,-5.780913) (49,-6.061189)};
\node[black] at (42,-3.33) {Even $n$};
\node[black] at (29,-4.35) {Odd $n$};
\end{tikzpicture}
\caption{Information shared by the two ordered endpoints on three
rows. Points use the exact integer counts of Section~\ref{sec:strip}
and numerical logarithms. Disks mark even lengths and open squares mark odd lengths.}
\label{fig:mi}
\end{figure}
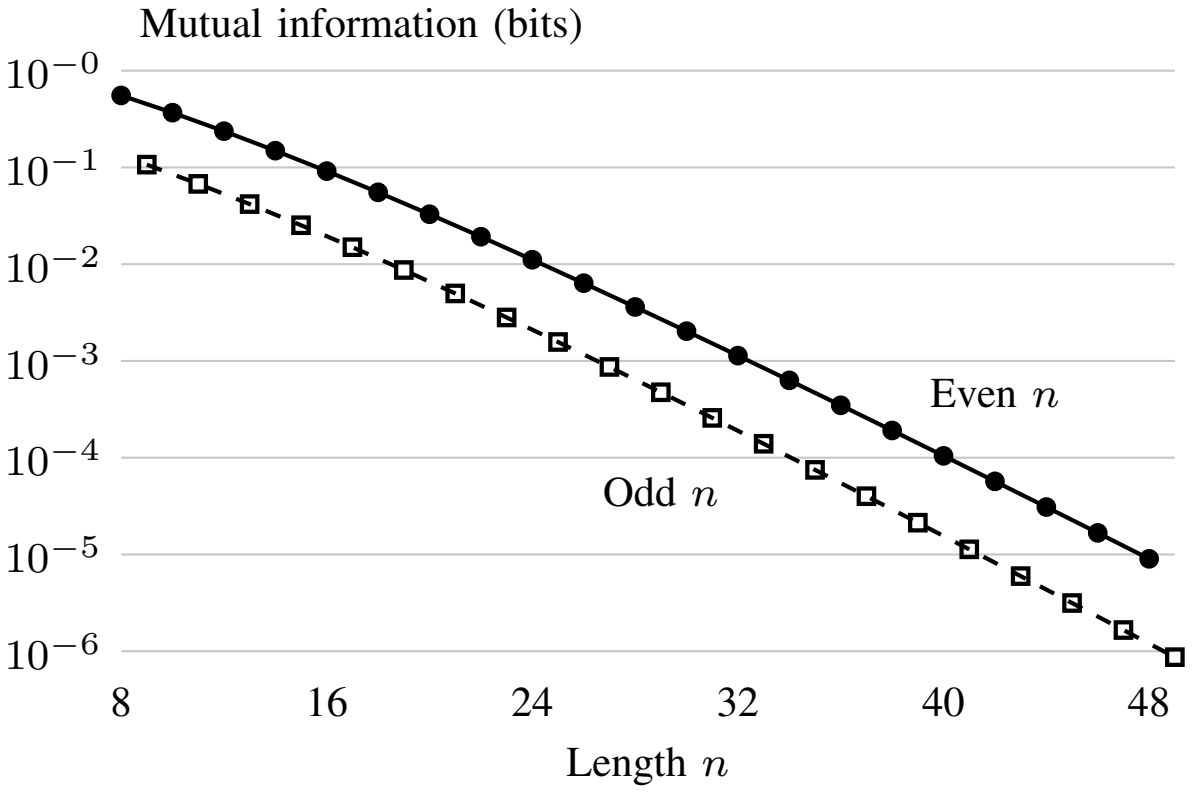

\subsection{Leading constants on three rows}
\label{sec:sharp}

The product formula also gives the constant for odd lengths
and a second term for even lengths. Let $I_n$ be the mutual
information on three rows. In this subsection $\ln$ denotes
the natural logarithm. Define $f(x)=x\ln x-x+1$, including
$f(0)=1$, and put $u=3/4$. Set
\begin{align*}
 A_o={}&41/4+u^2[f(16/9)+3]+2\\
       &+4u^2[f(8/9)+f(10/9)]\\
       &+\sum_{h\ge1}2^{h+1} f(1-4^{-h}),\\
 A_e={}&29/2+4u^2[f(16/9)+f(4/9)]\\
       &+4u[f(2/3)+1]+\sum_{h\ge2}2^h f(1-2^{3-2h}).
\end{align*}
Both series converge geometrically because $f(1-t)\le t^2$
for $0\le t\le1$. Write $c=24/121$ and
$B=-2\sum_{i=1}^3 (i/6)\ln(i/6)-\ln6$.

\begin{theorem}\label{thm:sharp}
In bits, with $\alpha=A_o/(W^2\ln2)$ and
$\beta=A_e/(W^2\ln2)+c[(1-\ln c+B)/\ln2-1/3]$,
\begin{align*}
 2^k I_{2k+1}&=\alpha k+O(1),\\
 2^k I_{2k}&=c k^2+\beta k+O(1).
\end{align*}
Numerically $\alpha\simeq0.68001524$ and
$\beta\simeq1.67276394$.
\end{theorem}

\begin{IEEEproof}
For $Q=q\otimes q$ as before, let $R=N/(2^{n-2}w(X)w(Y))$
on its support, with $R=0$ at impossible pairs. For the moment
work in nats. If $z=\mathbb E_Q R$, then
$P^+=RQ/z$ and
\[
 D_{\rm nat}(P^+\|Q)=\frac{\mathbb E_Q f(R)-f(z)}{z}.
\]
Classify a coordinate as outer ($O$) at depth $2a$ or middle
($M$) at depth $2a+1$. Use $b$ for the second index and put
$j=k-a-b$. For $a,b>0$ the product weight is $2^{j-k}$
times $u^t/W^2$ for each row choice, where $t$ counts outer
coordinates. The nonunit ratios for nonnegative gaps are
listed below, with repetitions indicated explicitly. Mixed
types include both orders.
\begin{center}
\begin{tabular}{cccl}
\toprule
$n$ & Type & $j$ & Ratios $R$\\
\midrule
$2k+1$ & $OO$ & 0 & $16/9,0,0,0$\\
 & $OO$ & 1 & $8/9,8/9,10/9,10/9$\\
 & $MM$ & $j\ge1$ & $1-4^{1-j}$\\
\midrule
$2k$ & $OO$ & 1 & $16/9,16/9,4/9,4/9$\\
 & $OM$ & 1 & $2/3,2/3,0,0$\\
 & $MM$ & $j\ge2$ & $1-2^{3-2j}$\\
\bottomrule
\end{tabular}
\end{center}
For example, on odd lengths two middle vertices have
$g=2j-2$. At $j=1$ they coincide. At larger $j$ the
$Z_xZ_y$ term in \eqref{eq:stripfactor} gives the stated
deficit. The other entries follow by substituting the two outer
profiles and the middle profile in
\eqref{eq:stripfactor}--\eqref{eq:stripzero}.

For negative gap, $R=0$. Summing $2^j u^t$ over these indices
and row choices gives $4u^2+2+8u=41/4$ on odd lengths
and $8u^2+4+8u=29/2$ on even lengths. For each fixed $j$
there are $(k-j-1)_+$ choices of positive $a,b$. Replacing
this number by $k$ costs $O(2^{-k})$ overall since the
weighted series for $f$ have finite first absolute moments in
$j$. The boundary indices $a=0$ or $b=0$ also cost
$O(2^{-k})$: by \eqref{eq:err} the ratio deficit in absolute
value is bounded by $C\min(1,4^{-j})$, including these indices.
Thus $\mathbb E_Q f(R)=A k2^{-k}/W^2+O(2^{-k})$
with $A=A_o$ or $A_e$.

For fixed first index $a$, sum the same deficit bound against
$O(2^{-b})$ over $b$. This gives
$|\mathbb E_Q[R\mid X]-1|=O(\min(1,2^{a-k}))$.
Its square has expectation $O(2^{-k})$ under $q$. Since
$f(x)\le(x-1)^2$ and $z=1+O(k2^{-k})$, each marginal
relative entropy is $O(2^{-k})$. Subtracting both from the
joint divergence gives the expansion for $I_{P^+}$, completing
the odd case.

Finally, at even length \eqref{eq:bad} gives
$p=c(k-1/3)2^{-k}+O(k^2 4^{-k})$. Within $E$, measure
counts in units of $2^{k-2}$. The joint table has $6k-2$
units, with each nonzero cell one unit except two boundary
cells of two units. In each successive two-column block the
first endpoint has three positive marginal weights $1,3,2$,
up to the two boundary blocks. These arise from one same-column
choice per column and four adjacent-column choices starting
in the second column of the block. Reflection through the
center gives the same weight multiset for the second endpoint.
Thus conditional mutual information is $\ln k+B+O(1/k)$
in nats. The $\ln k$ term cancels the one in $-\ln p$ when
adding the entropy of the shared bit. Using
$-p\ln p-(1-p)\ln(1-p)=p(1-\ln p)+O(p^2)$ and converting
to bits yields the stated second coefficient.
\end{IEEEproof}

\section{A change in endpoint separation}
\label{sec:aggregate}
Let $H_m(n)$ count unoriented Hamiltonian paths in $R(m,n)$,
with no endpoints prescribed. For a uniformly chosen path, let $L$
be the number of columns strictly before its first endpoint and $G$
the absolute difference of the endpoint columns. In particular
$0\le L+G\le n-1$. The following contrast concerns fixed widths.

\begin{theorem}\label{thm:gap}
Define $X_4=G$ and $X_m=n-1-G$ for $m=3,5$. Then
\begin{equation}
 \sup_{n\ge 1}\mathbb E[(21/20)^{X_m}]<\infty,\qquad m=3,4,5.
\end{equation}
At width four, for some $0<\theta<1$, uniformly in $0\le j<n$,
\begin{equation}
 n\Pr(L=j)=1+O(\theta^j+\theta^{n-1-j}+1/n).
 \label{eq:local4}
\end{equation}
Thus either endpoint at width four has maximum column probability
$O(1/n)$, by reflection. At widths three and five the endpoints
stay near opposite ends with exponentially decaying tail probabilities.
\end{theorem}

\subsection{Marking cuts}

Sweep the rectangle by columns and keep one slot per crossing edge
plus one for the vertical edge during a column. A vacant slot is zero.
Equal positive labels mean that the two stubs belong to one path
component on the processed side. Canonically number components in
order of first occurrence. A label occurs once or twice. Each
singleton has exactly one completed endpoint, so the number $s$
of singletons records how many endpoints lie behind the cut.

At each vertex choose east and south edges so that the total degree,
including west and north edges, is one or two. Forbid a south edge in
the last row. Join incoming components when both incoming edges are
present, rejecting a join of identical labels because it makes a cycle.
Reject more than two singletons and reject any disappearing component
unless the entire frontier clears at the final vertex. Each surviving
complete edge set is a spanning path, and each path has a unique
sequence of local choices. The same rules work for deleted vertices
by requiring degree zero there and checking completion at the last
occupied vertex, with the one-vertex case handled separately.

For full columns, let $T$ count transitions to nonempty states and
$f$ count ways to finish a column with empty frontier. Include the
empty starting state with unit vector $e$. A cut with $s=1$ separates
the endpoints. To mark $X_m$, multiply each transition of $T$ by $u$
if its destination has $s=1$ at width four, or $s\ne1$ at widths
three and five. For $L$ mark $s=0$ instead. Thus the marked series is
\begin{align}
 F_m(z,u)&=\sum_{n\ge1}z^{n-1}\sum_{\text{paths}}u^{X_m}
 \nonumber\\
 &=e^{\mathsf T}(I-zT(u))^{-1}f.
\end{align}
Write $F^L$ for the analogous series marking $L$ at width four.

\subsection{Finite polynomial certificates}

The factors below specify the denominators. In this display all
polynomials have argument $z$.
\begin{align*}
 A_3&=1-2z,\quad B_3=1-2z^2,\quad C_3=1-z,\\
 A_4&=1-2z-2z^2+2z^3-z^4,\\
 B_4&=(1-z-z^2)(1-z-3z^2-z^3+z^4),\\
 A_5&=1-5z+2z^2+8z^3-8z^4+z^5-z^6,\\
 B_5&=1-11z^2-2z^6,\\
 C_5&=(1-3z+z^3)(1-z^2)(1-3z^2)(1-4z^2).
\end{align*}
Define
\begin{align*}
 Q_m&=A_m(z)C_m(z)B_m(uz)^2\quad (m=3,5),\\
 Q_4&=A_4(z)^2 B_4(uz),\\
 Q^L&=A_4(z)A_4(uz) B_4(z).
\end{align*}
For each row below, the numerator $P$ is the truncation of $QF$
through $z^{k-1}$. The certificate establishes $QF=P$ identically.
\begin{center}
\begin{tabular}{lrrr}
Series & States $D$ & $k$ & $\deg_z Q$\\ \hline
$F_3$ & 13 & 8 & 6\\
$F_4, F^L$ & 35 & 16 & 14\\
$F_5$ & 105 & 29 & 27
\end{tabular}
\end{center}

Here are reproducible details of the finite computation in
\texttt{aggregate.py}. Enumerate reachable column states from $e$
at $u=1$. For each integer $u=0,\ldots,D+k-1$, initialize
$v=e^{\mathsf T}$ and repeat $D+k$ times, recording $vf$ and
then replacing $v$ by $vT(u)$. Convolve these recorded values
with the coefficients of $Q$. In each row all entries numbered
$k$ through $k+D-1$ (zero based) are zero. Each such entry
at index $i$ has degree at most $i$ in $u$, so these zeros are
polynomial identities. Since $k\ge\deg_z Q$, the residual sequence
from index $k$ has the form $wT(u)^j f$ for $j\ge0$ with fixed
row vector $w$. Cayley--Hamilton propagates the $D$ consecutive
zeros to all later indices. This check avoids any extrapolation
from a fitted recurrence.

At $u=1$ these formulas give recurrences for the totals
tabulated in~\cite{faasetable,oeis3,oeis4,oeis5}. Using the method of Bostan and Mori~\cite{bostan},
to extract a coefficient of index $i=n-1$, multiply numerator and denominator
by $Q(-z,1)$. Keep the numerator coefficients of parity $i\bmod 2$
and the even denominator coefficients, renumbering consecutively.
Repeat with $\lfloor i/2\rfloor$. Degrees stay bounded for fixed
width, giving $O(\log n)$ arithmetic operations after preprocessing.
The bit cost grows with the size of the answer.

\subsection{Dominant poles and the location law}

\begin{IEEEproof}[Proof of Theorem~\ref{thm:gap}]
Write $\rho_m$ for the positive root of $A_m$ in the interval
in the table, and $\lambda_m=1/\rho_m$.
\begin{center}
\begin{tabular}{crr}
$m$ & interval for $10^6\rho_m$ & $R_m$\\ \hline
3 & $(499999,500001)$ & $3/5$\\
4 & $(393915,393916)$ & $2/5$\\
5 & $(239953,239954)$ & $1/4$
\end{tabular}
\end{center}
Within $|z|\le R_m$, $A_m$ has just one zero counting
multiplicity, $C_m$ when present has none, and $B_m$ has none
even in $|z|\le 21R_m/20$. For an exact check, scale the tested
disk to unit radius and iterate
$h_{j+1}(z^2)=h_j(z)h_j(-z)$. This squares roots and preserves
the interior count. Within eight iterations, the absolute
coefficient of degree one for $A_m$, or of degree zero for
the other factors, exceeds the sum of the other absolute
coefficients. Rouch\'e's theorem gives the asserted counts.
At the interval bounds $A_m$ changes sign from positive to
negative. Evaluating the positive terms of $P_m(z,1)$ at the
lower bound and negative terms at the upper gives a positive
lower bound throughout. These rational checks are also in
\texttt{aggregate.py}.

Consequently at $u=1$ the only dominant pole is $\rho_m$,
simple at widths three and five and double at width four.
Expanding its principal part gives, with $c_m>0$,
\begin{equation}
 H_m(n)\sim c_m\lambda_m^n
 \begin{cases}n & m=4,\\1 & m=3,5.\end{cases}
\end{equation}
At $u=21/20$ the same pole has at most the same order and all
other poles remain outside the disk. The ratio of coefficients
to those at $u=1$ is bounded. Markov's inequality gives the
claimed exponential tails.

For $F^L$, put $v=uz$. Each numerator monomial $z^i u^j$
has $i\ge j$ and becomes $z^{i-j}v^j$. Thus we extract
$[z^{n-1-j}v^j]$ from a polynomial divided by
$A_4(z)B_4(z)A_4(v)$. Each separate reciprocal factor
$1/(A_4B_4)$ and $1/A_4$ has coefficients of the form
$\rho_4^{-t}(a+O(\theta^t))$ with its own constant $a$ and
$\theta=\rho_4/R_4<1$. Multiplying and summing the finitely
many numerator shifts gives
\[
 \rho_4^{1-n}\bigl(b+O(\theta^j+\theta^{n-1-j})\bigr).
\]
The constant $b$ is positive by the numerator check at $u=1$.
Summing over $j$ gives $\rho_4^{1-n}(nb+O(1))$ and division
yields~\eqref{eq:local4}.
\end{IEEEproof}

The same argument gives the entire limiting law. With $d_4=1$
and $d_3=d_5=2$, let
\begin{equation}
 M_m(u)=\frac{P_m(\rho_m,u)}{P_m(\rho_m,1)}
 \left(\frac{B_m(\rho_m)}{B_m(u\rho_m)}\right)^{d_m}.
 \label{eq:gaplimit}
\end{equation}
Then $\mathbb E[u^{X_m}]\to M_m(u)$ uniformly on
$|u|\le21/20$. Indeed, the leading pole coefficients give this
ratio, and after subtraction of the principal part the analytic
remainder is uniformly bounded on $|z|=R_m$ by compactness.
At width four the lower order pole term contributes $O(1/n)$
after normalization. Cauchy's formula now gives convergence of
all moments. In particular, evaluating $M'_m(1)$ gives limiting
means of approximately $4.364$, $14.984$, and $7.643$ for
$m=3,4,5$, respectively. Even though $G$ stays bounded in mean
for width four, its typical scale can matter on short grids.

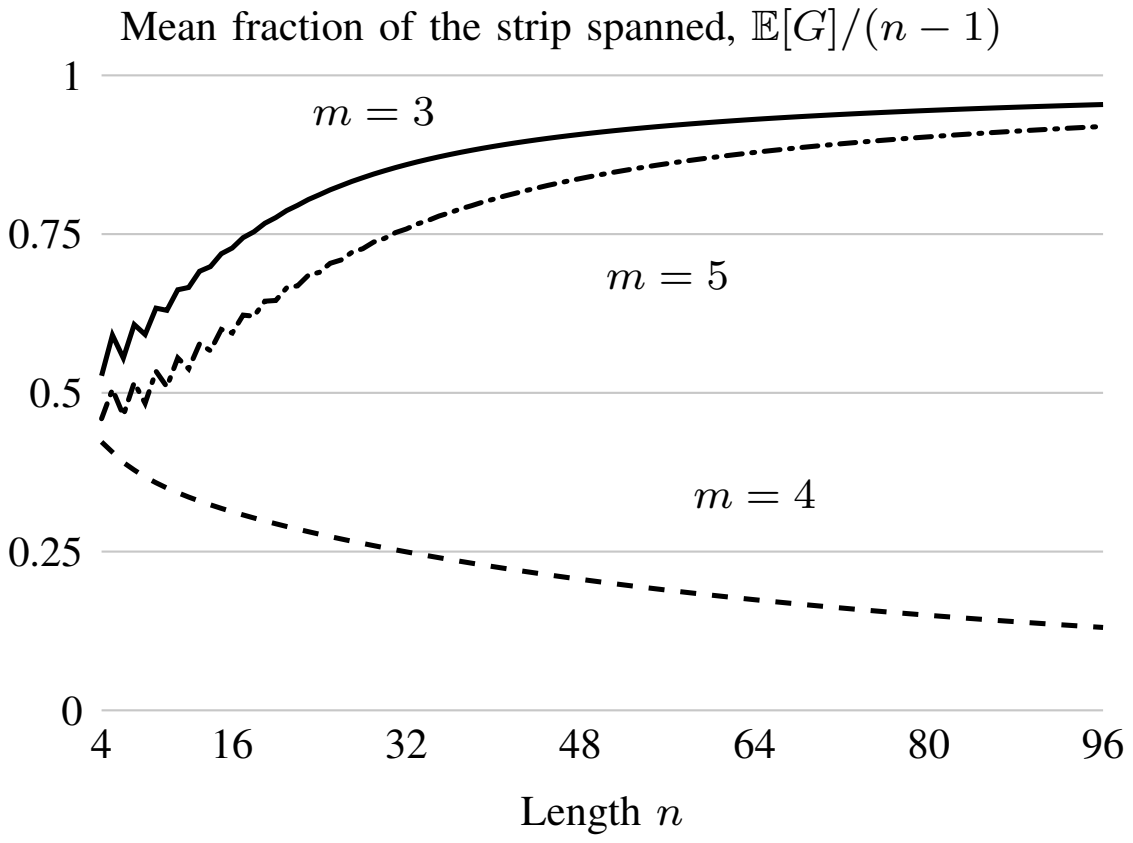
\begin{figure}[t]
\centering
\begin{tikzpicture}[x=.072cm,y=4.2cm,font=\footnotesize]
\foreach \v in {0,0.25,0.5,0.75,1}{
 \draw[black!22] (4,\v)--(96,\v);
 \node[left,black] at (4,\v) {\v};
}
\foreach \n in {4,16,32,48,64,80,96}{
 \node[below,black] at (\n,0) {\n};
}
\node[below,black] at (50,-.105) {Length $n$};
\node[above right,black] at (4,1.01) {Mean fraction of the strip spanned, $\mathbb E[G]/(n-1)$};
\draw[black,line width=.95pt] plot coordinates {(4,0.526882) (5,0.590909) (6,0.554762) (7,0.607558) (8,0.591888) (9,0.633386) (10,0.629930) (11,0.662343) (12,0.665955) (13,0.691456) (14,0.698803) (15,0.719092) (16,0.728061) (17,0.744404) (18,0.753723) (19,0.767055) (20,0.776018) (21,0.787028) (22,0.795295) (23,0.804498) (24,0.811945) (25,0.819726) (26,0.826351) (27,0.833001) (28,0.838864) (29,0.844603) (30,0.849786) (31,0.854785) (32,0.859373) (33,0.863764) (34,0.867841) (35,0.871725) (36,0.875363) (37,0.878824) (38,0.882084) (39,0.885186) (40,0.888122) (41,0.890919) (42,0.893575) (43,0.896109) (44,0.898523) (45,0.900829) (46,0.903032) (47,0.905140) (48,0.907157) (49,0.909092) (50,0.910947) (51,0.912728) (52,0.914439) (53,0.916084) (54,0.917667) (55,0.919192) (56,0.920661) (57,0.922078) (58,0.923445) (59,0.924765) (60,0.926040) (61,0.927273) (62,0.928465) (63,0.929619) (64,0.930736) (65,0.931818) (66,0.932867) (67,0.933884) (68,0.934871) (69,0.935829) (70,0.936759) (71,0.937662) (72,0.938540) (73,0.939394) (74,0.940224) (75,0.941032) (76,0.941818) (77,0.942584) (78,0.943329) (79,0.944056) (80,0.944764) (81,0.945455) (82,0.946128) (83,0.946785) (84,0.947426) (85,0.948052) (86,0.948663) (87,0.949260) (88,0.949843) (89,0.950413) (90,0.950970) (91,0.951515) (92,0.952048) (93,0.952569) (94,0.953079) (95,0.953578) (96,0.954067)};
\draw[black,dashed,line width=.95pt] plot coordinates {(4,0.422705) (5,0.406561) (6,0.390360) (7,0.378462) (8,0.367440) (9,0.358435) (10,0.350079) (11,0.342722) (12,0.335867) (13,0.329566) (14,0.323642) (15,0.318071) (16,0.312782) (17,0.307745) (18,0.302924) (19,0.298296) (20,0.293839) (21,0.289537) (22,0.285376) (23,0.281343) (24,0.277429) (25,0.273625) (26,0.269924) (27,0.266318) (28,0.262803) (29,0.259373) (30,0.256024) (31,0.252751) (32,0.249552) (33,0.246423) (34,0.243361) (35,0.240363) (36,0.237427) (37,0.234551) (38,0.231733) (39,0.228970) (40,0.226262) (41,0.223605) (42,0.221000) (43,0.218444) (44,0.215936) (45,0.213474) (46,0.211058) (47,0.208686) (48,0.206357) (49,0.204070) (50,0.201824) (51,0.199618) (52,0.197451) (53,0.195322) (54,0.193230) (55,0.191175) (56,0.189156) (57,0.187171) (58,0.185221) (59,0.183303) (60,0.181419) (61,0.179566) (62,0.177745) (63,0.175954) (64,0.174193) (65,0.172461) (66,0.170758) (67,0.169084) (68,0.167436) (69,0.165816) (70,0.164222) (71,0.162654) (72,0.161112) (73,0.159594) (74,0.158100) (75,0.156631) (76,0.155185) (77,0.153761) (78,0.152360) (79,0.150982) (80,0.149624) (81,0.148288) (82,0.146973) (83,0.145678) (84,0.144403) (85,0.143147) (86,0.141911) (87,0.140693) (88,0.139494) (89,0.138312) (90,0.137149) (91,0.136003) (92,0.134874) (93,0.133761) (94,0.132665) (95,0.131585) (96,0.130521)};
\draw[black,dash pattern=on 3pt off 1.8pt on .55pt off 1.8pt,line cap=round,line width=.95pt] plot coordinates {(4,0.459245) (5,0.505550) (6,0.464513) (7,0.516226) (8,0.483573) (9,0.534072) (10,0.509438) (11,0.554987) (12,0.537772) (13,0.577247) (14,0.566396) (15,0.599925) (16,0.594213) (17,0.622426) (18,0.620666) (19,0.644335) (20,0.645476) (21,0.665355) (22,0.668519) (23,0.685280) (24,0.689770) (25,0.703982) (26,0.709263) (27,0.721397) (28,0.727073) (29,0.737512) (30,0.743304) (31,0.752355) (32,0.758070) (33,0.765981) (34,0.771497) (35,0.778463) (36,0.783708) (37,0.789886) (38,0.794821) (39,0.800338) (40,0.804951) (41,0.809907) (42,0.814200) (43,0.818678) (44,0.822662) (45,0.826730) (46,0.830423) (47,0.834135) (48,0.837559) (49,0.840960) (50,0.844135) (51,0.847263) (52,0.850211) (53,0.853099) (54,0.855840) (55,0.858514) (56,0.861066) (57,0.863550) (58,0.865930) (59,0.868244) (60,0.870468) (61,0.872628) (62,0.874710) (63,0.876732) (64,0.878685) (65,0.880581) (66,0.882415) (67,0.884197) (68,0.885924) (69,0.887602) (70,0.889230) (71,0.890812) (72,0.892350) (73,0.893845) (74,0.895298) (75,0.896713) (76,0.898090) (77,0.899431) (78,0.900737) (79,0.902010) (80,0.903250) (81,0.904459) (82,0.905639) (83,0.906790) (84,0.907913) (85,0.909009) (86,0.910079) (87,0.911125) (88,0.912146) (89,0.913145) (90,0.914121) (91,0.915075) (92,0.916008) (93,0.916921) (94,0.917814) (95,0.918689) (96,0.919545)};
\node[black] at (29,.944) {$m=3$};
\node[black] at (56,.685) {$m=5$};
\node[black] at (64,.34) {$m=4$};
\end{tikzpicture}
\caption{Mean endpoint separation divided by the maximum possible
separation. Each ordinate uses the exact first moment from the
column transfer. The two upper curves tend to one. The dashed
curve tends to zero.}
\label{fig:gaps}
\end{figure}

Figure~\ref{fig:gaps} compares the finite lengths. To compute
the mean, mark each cut with one completed endpoint by $u$ for
all widths. Propagate a pair of integers $(c,d)$ giving the
weight and its derivative at $u=1$. Each marked transition
of multiplicity $a$ contributes $(ac,a(d+c))$, and an unmarked
one contributes $(ac,ad)$. The final ratio $d/c$ equals
$\mathbb E G$. For example, on 32 columns the means are
$26.641$, $7.736$, and $23.500$ in order of increasing width.

\subsection{Information at widths four and five}
\begin{corollary}
For the ordered endpoint coordinates $X,Y$ at width four,
$I(X;Y)=\log_2 n+O(1)$. At width five,
$\mathsf H(X,Y)=O(1)$.
\end{corollary}
\begin{IEEEproof}
For any nonnegative integer variable $V$ with finite mean,
$\mathsf H(V)\le 1+\mathbb E V$ by comparison to the
geometric law $2^{-v-1}$. At width four, \eqref{eq:local4}
gives $\mathsf H(X)\ge-\log_2\max_x\Pr(X=x)\ge\log_2 n-O(1)$.
Given $Y$, specifying $G$ and a row determines $X$.
Hence $\mathsf H(X\mid Y)\le\mathsf H(G)+2=O(1)$ by
Theorem~\ref{thm:gap}. The upper bound follows from
$\mathsf H(X)\le\log_2(4n)$. At width five both depths are
bounded by $n-1-G$, whose mean is bounded. Applying the same
entropy inequality to each depth and including the two row
indices proves the claim.
\end{IEEEproof}

\subsection{Independence on five rows}

Concentration near opposite ends alone would allow the two endpoint
rows to remain correlated. A separate spectral check rules this out.

\begin{theorem}
On five rows there is a law $q_5$ on depth and row and a constant
$\eta<1$ such that
\[
 \|\mathcal L(X,Y)-q_5\otimes q_5\|_{\rm TV}=O(\eta^n),
 \qquad I(X;Y)=O(n\eta^n).
\]
\end{theorem}

\begin{IEEEproof}
Restrict the unweighted column matrix to its 45 reachable states
with one singleton, obtaining $U$. The polynomial $\det(I-zU)$
has degree 28, is divisible by $A_5(z)$, and has just one root
in $|z|\le1/4$, counting multiplicity. For reproducibility,
\texttt{spectral.py} starts with $d_0=1$ and computes
\[
 d_k=-\frac{1}{k}\sum_{j=1}^k d_{k-j}\operatorname{tr}(U^j),
 \qquad 1\le k\le45.
\]
These are the determinant coefficients by Newton's identities.
Division by $A_5$ gives the following quotient in ascending order,
with zero remainder:
\[
\begin{array}{rrrrr}
1&-5&-10&86&-22\\
-555&658&1541&-3254&-934\\
6679&-3992&-4568&7639&-2572\\
-3181&3693&-1081&-459&506\\
-170&-24&24&&
\end{array}
\]
The root-squaring test of Section~\ref{sec:aggregate} on the
determinant gives degree-one dominance on the scaled unit circle.
Thus $\lambda=\lambda_5>4$ is simple and all remaining eigenvalues
have modulus strictly below four. In particular
$U^h=\lambda^h ab^{\mathsf T}+O(4^h)$ entrywise, for nonnegative
right and left eigenvectors with $b^{\mathsf T}a=1$.

For fixed $x=(\ell,i)$ and $y=(r,j)$ with $g=n-1-\ell-r>0$,
write $\alpha_x$ for the row of counts through the first endpoint
column with that endpoint prescribed. Let $\beta_y$ be the column
of completion counts from each possible state just before the last
endpoint column, prescribing the second endpoint. These vectors
depend only on the indicated local coordinates. All $g-1$ interior
columns maintain exactly one completed endpoint. The count is
therefore $\alpha_x U^{g-1}\beta_y$.

By the simple pole estimate,
$H_5(n)=c_5\lambda^n+O(4^n)$. Dividing gives the pointwise limit
\[
 \pi(x,y)=
 \frac{(\alpha_x a)(b^{\mathsf T}\beta_y)}
      {c_5\lambda^{2+\ell+r}}.
\]
Theorem~\ref{thm:gap} gives uniformly exponentially small mass
outside $\ell+r\le K$ as $K$ increases. Hence $\pi$ has total
mass one, and inherits the same tail bound. The factorization and
left--right reflection show that $\pi=q_5\otimes q_5$.
Equal-column ties have vanishing probability.

For a rate, each column has at most $2^{10}$ local edge choices.
For $\ell+r\le\delta n$ the error per pair after normalization
is at most $C2^{10\delta n}(4/\lambda)^n$. Choose $\delta>0$
small enough that this base is below one. Summing over $O(n^2)$
pairs and adding the exponentially small tails gives the asserted
total variation rate, increasing $\eta$ slightly if necessary.
By marginalization and the triangle inequality the distance $v$
to the product of the actual marginals is also $O(\eta^n)$.
Couple these two finite laws by matching their common mass,
so the mismatch probability is $v$. Conditioning on mismatch
bounds their entropy difference by $h_2(v)+v\log_2(25n^2)$.
That difference is exactly the mutual information.
\end{IEEEproof}

\section{A width criterion and certificates through twelve rows}
\label{sec:sectors}
A comparison of two smaller matrices suffices to extend the results
without factoring the marked series. Use the reachable column states
of Section~\ref{sec:aggregate}. Write $Z$ for the principal submatrix
on nonempty states with zero singletons and $U$ for that on states
with one singleton. Neither matrix includes the initial state.
The number of singletons cannot decrease before completion. We can
scan the tail after the second endpoint from the opposite direction,
so we never need the two-singleton matrix.

Write $z_d$ for the row counting tails of length $d$ with no
endpoint, allowing the empty state only at $d=0$. For $d\ge1$
we have $z_d=z_1 Z^{d-1}$ on the nonempty coordinates. The
notation $\rho(A)$ denotes spectral radius.

\begin{theorem}[Growth comparison]\label{thm:criterion}
Fix $m\ge3$. The following sufficient conditions hold.
\begin{enumerate}
\item Suppose $\lambda=\rho(U)>\rho(Z)$ and a unique irreducible
component of $U$ has radius $\lambda$. Suppose this component is
primitive and contains the single crossing in row one.
Then $H_m(n)\sim C\lambda^n$ with $C>0$, and the ordered endpoint
law converges exponentially in total variation to a product of
identical laws measured from opposite ends. Mutual information
decays exponentially.
\item Suppose $m$ is even, $Z$ is primitive and
$\lambda=\rho(Z)>\rho(U)$. Then $H_m(n)\sim Cn\lambda^n$
with $C>0$. There is a limiting law $\nu$ on the gap and two rows
$(G,i,j)$ with an exponential tail in $G$. With entropies under
this law,
\begin{align}
 I(X;Y)&=\log_2 n+\mathsf H_\nu(i)+\mathsf H_\nu(j)
 \nonumber\\[-2pt]
 &\quad-\mathsf H_\nu(G,i,j)+O((\log n)/n).
 \label{eq:constant}
\end{align}
\end{enumerate}
For each odd width from three through eleven the first condition
holds. For each even width from four through twelve the second holds.
\end{theorem}

\begin{IEEEproof}
\emph{Separation of the two tails.}
For a fixed mark $a=(g,i,j)$ there is a nonnegative matrix
$K_a$ such that the number of paths with these rows, gap and
tail lengths is
\begin{equation}
 N_{\ell,r,a}=z_\ell K_a z_r^{\mathsf T},
 \qquad \ell+r+g=n-1.
 \label{eq:twotails}
\end{equation}
Each entry counts fillings of the central $g+1$ columns with the
specified endpoints and the two specified boundary connectivities.
To construct it for $g\ge1$, introduce the left endpoint in one
column, apply $U^{g-1}$, and test the possible last-column fillings
against the reflected right boundary. Each stub is matched in row;
the resulting edge set must be a single path. Thus
$K_a=D_i U^{g-1} F_j$ for fixed nonnegative matrices $D_i,F_j$.
The case $g=0$ uses just one column and requires $i<j$.
For any $\beta>\rho(U)$ we therefore have $\|K_a\|=O(\beta^g)$.
All constants in this proof may depend on width.

\emph{Dominance of $U$.}
By Perron--Frobenius and block triangularization the leading
eigenvalue is simple, with no other eigenvalue of its modulus.
Choose $\gamma<\lambda$ above both $\rho(Z)$ and all subleading
moduli of $U$. Then
$U^h=\lambda^h v w^{\mathsf T}+O(\gamma^h)$ with nonnegative
vectors and $\|z_d\|=O(\gamma^d)$. After division by $\lambda^n$,
the leading term of \eqref{eq:twotails} is the product
\[
 \lambda^{-1-\ell} z_\ell D_i v
 \ \cdot\ \lambda^{-1-r} w^{\mathsf T} F_j z_r^{\mathsf T}.
\]
It is summable and has positive mass. In a first column the
vertical path starting at the bottom can leave in row one,
and the reverse construction completes the last column. The
single crossing in row one lies in the leading component.
For every admissible $g\ge1$ the error after scaling is
$O((\gamma/\lambda)^n)$. The same bound applies at $g=0$ to
both the actual and product terms. Outside $\ell+r\le n-1$
the product tail is $O(n(\gamma/\lambda)^n)$ after summation.
Thus the total error is exponentially small, proving the count
and product limit. Reflection identifies the two factors after
normalization. The entropy coupling bound used for five rows
proves the information assertion.

\emph{Dominance of $Z$.}
Now take $\gamma<\lambda$ above $\rho(U)$ and the subleading
moduli of $Z$. Primitivity gives
$z_d=\lambda^d(b+O(\theta^d))$ for $\theta=\gamma/\lambda$,
including $d=0$ by enlarging the constant. Here $b$ is positive
on every nonempty tail state and zero on the empty one.
Set $h_a=\lambda^{-1-g} bK_a b^{\mathsf T}$.
Then $h_a=O(\theta^g)$ and
\begin{equation}
 \lambda^{-n}N_{\ell,r,a}
 =h_a+O\bigl(\theta^g(\theta^\ell+\theta^r)\bigr).
 \label{eq:flat}
\end{equation}
The sum $C=\sum_a h_a$ is positive. To see this, tile a
four-column rectangle by two-row ladders and take each perimeter
cycle. At each interface remove the two facing horizontal edges
between columns two and three and insert the two vertical edges
joining the ladders. This merges successive cycles. Deleting the
top edge between columns two and three gives a path with two
nonempty tails, as required.

Summing the error in \eqref{eq:flat} costs $O(1)$, whereas
$\sum_{g<n,i,j}(n-g)h_a=nC+O(1)$. Set $\nu(a)=h_a/C$.
The joint law of $(L,G,i,j)$ is within $O(1/n)$ in total
variation of a uniform $L$ on $\{0,\ldots,n-1\}$ independent
of $\nu$. Indeed, the inadmissible shifts cost at most
$\mathbb E_\nu G/n$. The same reasoning holds with $r$ in
place of $L$. To pass to entropies, restrict $\nu$ to $g<n$
and renormalize. This changes its entropy exponentially little
by the geometric bound. The resulting alphabets have size
$O(n^2)$, so the entropy error is $O((\log n)/n)$ by coupling.
Use the bijection of $(X,Y)$ with $(L,G,i,j)$ and subtract the
joint entropy from the sum of the two marginal entropies. This
gives \eqref{eq:constant}.

\emph{Finite certificates.}
The construction below verifies the hypotheses at the stated
widths. A column transfer need never be stored as a dense matrix.
The script \texttt{sectors.py} starts from the empty frontier
and enumerates reachable pairs of a row phase and a frontier
using the vertex rules of Section~\ref{sec:aggregate}. Reject
empty destinations and destinations with more than one singleton.
Retain only singleton-preserving edges for the matrix products,
but explore the other transitions to seed the one-singleton states.
Every column is a product of $m$ sparse layers.

\begin{table}[t]
\centering
\caption{Exact growth certificates. The last four columns are
scaled by $10^3$. The interval bounds the dominant component.
$R$ bounds its complement in the same sector and $O$ bounds
the other sector.}
\label{tab:sectors}
\begin{tabular}{rrrrrrrr}
\toprule
$m$ & $|Z|$ & $|U|$ & $|D|$ & Low & High & $R$ & $O$\\
\midrule
3&3&6&4&2000&2000&1000&1415\\
4&6&16&6&2538&2539&0&2370\\
5&19&45&20&4167&4168&2880&3320\\
6&32&120&32&5652&5653&0&5348\\
7&113&354&114&8908&8909&6944&7527\\
8&182&912&182&12382&12383&0&11829\\
9&706&2835&707&19170&19171&15878&16834\\
10&1117&7070&1117&26999&27000&0&25980\\
11&4647&22968&4648&41372&41373&35551&37964\\
12&7280&55776&7280&58743&58764&0&56864\\
\bottomrule
\end{tabular}
\end{table}

For odd $m$, find the component $D$ containing the single
crossing in row one. For even $m$, start with the adjacent pairs
$(1,2),(3,4),\ldots,(m-1,m)$ in $Z$. Intersect forward and
reverse reachability from the specified state in the layered
graph. At phase zero this gives precisely the column component.
For forward distances $d$ from the root, the gcd of
$d(u)+1-d(v)$ over internal edges $u\to v$ equals the period:
the differences telescope around cycles and each difference
is a difference of two closed-walk lengths using the same return
path. The gcd is $m$ in every row of Table~\ref{tab:sectors}.
All closed walks at the root group into columns of $m$ steps,
so the column period is one.

For each principal block $B$ under test take
$x=(I+B)^{32}\mathbf1$. The minimum and maximum of
$(Bx)_i/x_i$ bound $\rho(B)$ by iteration of the componentwise
inequalities. Each multiplication extends by zeros before
applying the layers and restricts to the block afterwards.
Integer division with outward rounding gives Table~\ref{tab:sectors}.
The lower bound exceeds both competing upper bounds in every row.
For even widths $D$ exhausts $Z$. This completes the checks.
\end{IEEEproof}

\section{A primitive component at every width}
\label{sec:structure}
The primitive components in Table~\ref{tab:sectors} admit a
width-independent description. On a column cut write $S$ for
the set of occupied rows. Put $p=m\bmod 2$ and define
\[
 q(S)=\sum_{i\in S}(-1)^{i-1}.
\]
A column containing no endpoint takes $S$ to $S'$ with
$q(S)+q(S')=2p$. Indeed, sum the degree equations with
alternating row signs. Each vertical edge cancels.
Call a cut balanced if $q(S)=p$. Equivalently its vacant rows
have equally many odd and even indices. Draw each connected
pair as an arc on the processed side of the cut. Planarity
forces these arcs to be noncrossing. A singleton is exposed if
no arc encloses it.

\begin{theorem}\label{thm:balance}
For $m=2k+p\ge2$ the nonempty balanced cuts carrying a
noncrossing matching with $p$ exposed singletons and no other
singletons form a primitive component. All these states are
reachable. Their number is
\begin{equation}
 \sum_{a=1-p}^k \binom{k+p}{a+p}\binom{k}{a}
 \frac{1}{a+p+1}\binom{2(a+p)}{a+p}.
 \label{eq:size}
\end{equation}
For even widths this component is all of $Z$. For odd widths
its radius strictly exceeds that of the remaining balanced
states of $U$.
\end{theorem}

\begin{IEEEproof}
Balance is invariant. An exposed singleton can be extended to
the exterior by a curve avoiding the arcs, so attaching a new
column cannot enclose it as long as it survives. To see this,
draw the original singleton as a strand continuing out of a
box to the left. The extended strand still connects to the left
side, while an enclosing arc would separate it from that side.
For even $m$, starting from an empty cut forces $q=0$
throughout a tail. It remains to prove mutual reachability.

\emph{Filling vacancies.}
Write 1 for occupied and 0 for vacant. In one column use
disjoint neighboring pairs with moves
$00\to11$, $01\to10$, or $10\to01$, passing every
unpaired 1 straight through. Each move uses one vertical edge.
The first creates an arc and the others shift an existing stub.
No incoming stubs are joined.

Partition the zeros into maximal runs. Pair off all zeros
inside each even run. Each odd run has the sign of its first
row, so the list of odd runs has equally many of both signs.
If nonempty, choose two successive odd runs with different
signs. In every odd run up to the first of these, leave the
rightmost zero to exchange with its right neighbor. In every
later odd run use the leftmost zero and its left neighbor.
Pair off the rest internally. The two groups cannot compete for
a single 1, since the facing ends of the chosen runs have odd
distance at least three. All other exchanges point in compatible
directions.

This reduces the vacancy count whenever a run has length at
least two. Otherwise choose the leftmost sign change and
continue moving the same two groups inward. Until two zeros
become adjacent, signs all flip, the same change is chosen,
and the selected odd distance decreases by two. Consequently
the process ends at a full cut.

\emph{Reaching a prescribed cut from a full one.}
Reverse the occupancy sequence just constructed. An exchange
is reversible. Reversing an arc creation requires capping two
adjacent occupied stubs. To choose a compatible matching before
a cap, start with the desired matching after it. Insert two
adjacent stubs $u,v$ in order. Take their immediate left
neighbor $a$ or use the reflected construction at the left
boundary. If $a$ has partner $b$, replace $ab$ by $au,vb$.
If $a$ is the singleton, pair $a$ with $u$ and make $v$ the
singleton. The construction is noncrossing and preserves
exposure. Capping $u,v$ now restores the required connection
without closing a cycle. There is always a neighbor because
the target is nonempty. For several disjoint caps, insert their
pairs successively, then contract in reverse order. Disjoint
caps have the same combined connectivity in one column, and
the exchanges merely preserve the order of the other stubs.
Working backwards determines a full matching from which the
desired state is reachable.

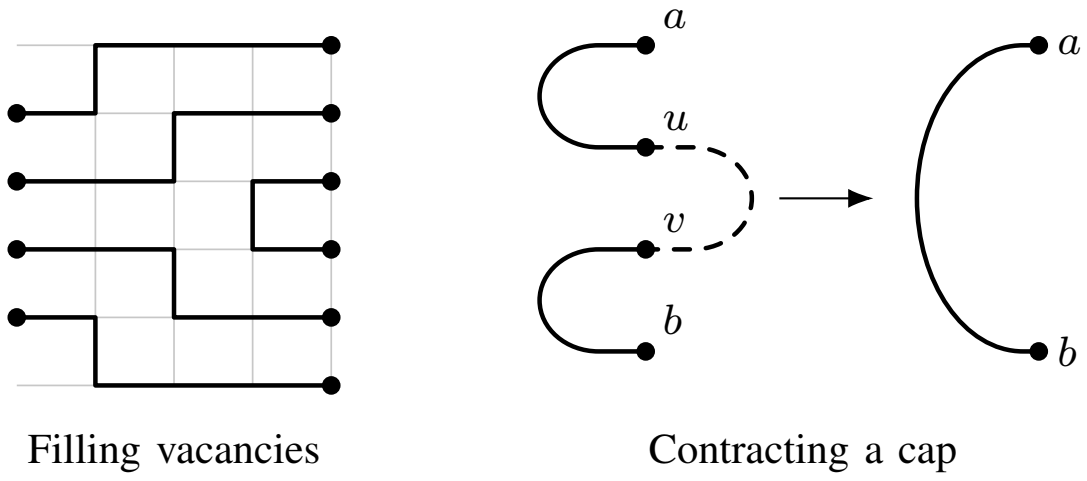
\begin{figure}[t]
\centering
\begin{tikzpicture}[x=.52cm,y=.45cm,font=\footnotesize]
\foreach \i in {0,1,2,3,4,5}{
 \draw[grid guide] (0,-\i)--(4,-\i);
}
\foreach \i in {1,2,3,4} {
 \draw[grid guide] (\i,0)--(\i,-5);
}
\draw[path edge]
 (0,-1)--(1,-1)--(1,0)--(4,0)
 (0,-2)--(2,-2)--(2,-1)--(4,-1)
 (0,-3)--(2,-3)--(2,-4)--(4,-4)
 (0,-4)--(1,-4)--(1,-5)--(4,-5)
 (4,-2)--(3,-2)--(3,-3)--(4,-3);
\foreach \i in {0,...,5}{
 \fill[black] (4,-\i) circle (\VertexRadius);
}
\foreach \i in {1,...,4}{\fill[black] (0,-\i) circle (\VertexRadius);}
\node[black] at (2,-6) {Filling vacancies};
\begin{scope}[shift={(8,0)}]
\draw[path edge] (0,0)--(-.6,0) arc (90:270:.75)--(0,-1.5)
 (0,-3)--(-.6,-3) arc (90:270:.75)--(0,-4.5);
\draw[path edge,dashed] (0,-1.5)--(.6,-1.5) arc (90:-90:.75)--(0,-3);
\foreach \y/\name in {0/a,-1.5/u,-3/v,-4.5/b}{
 \fill[black] (0,\y) circle (\VertexRadius);
 \node[above right,inner sep=3pt] at (0,\y) {$\name$};
}
\draw[black,-{Latex}] (1.7,-2.25)--(2.9,-2.25);
\draw[path edge] (5,0)--(4.8,0) arc[start angle=90,end angle=270,x radius=1.35,y radius=2.25]--(5,-4.5);
\foreach \y in {0,-4.5}{\fill (5,\y) circle (\VertexRadius);}
\node[right] at (5,0) {$a$};
\node[right] at (5,-4.5) {$b$};
\node[black] at (2,-6) {Contracting a cap};
\end{scope}
\end{tikzpicture}
\caption{Left, vacancies in rows one and six move inward until
a new arc fills them. Right, the dashed cap joins two distinct
components to restore the connection $ab$.}
\label{fig:moves}
\end{figure}

\emph{Full cuts.}
At a full cut two neighboring stubs in different components
can be joined in one column and replaced by an adjacent pair
in the next. Denote this operation by $E_i$ for stubs $i,i+1$.
It pairs them and joins their previous partners, transferring
a singleton when necessary. Force the pairs $(1,2),(3,4),\ldots$
in order, skipping a pair already present. This reaches the
adjacent matching with any singleton at the bottom.
Conversely, if an exposed singleton is wanted in row $j$, then
$j$ is odd. Apply $E_{m-1},E_{m-3},\ldots,E_{j+1}$ to move it
there. The remaining intervals have adjacent matchings.
In an even interval, renumber locally from one. If the desired
partner of 1 is $2h$, use $E_2,E_4,\ldots,E_{2h-2}$.
This connects 1 to $2h$ and leaves adjacent matchings inside
and beyond that pair. Recurse on both intervals. Every operation
in these lists joins distinct components.

A full adjacent matching is available in the first column by
using vertical edges within the pairs and, for odd $m$, making
the bottom vertex an endpoint. A full cut admits a self-loop by
passing straight through. This proves reachability, irreducibility
and period one. For \eqref{eq:size}, choose $a+p$ odd and $a$
even rows. At even width use the Catalan count of matchings.
At odd width append a final stub and pair it to the exposed
singleton, a bijection to noncrossing perfect matchings on
$2a+2$ stubs.

\emph{Strictness within the balanced sector.}
For odd width consider any sequence of columns staying in
balanced states with an enclosed singleton. Forget the input
matching and keep the edges of the sequence. They form disjoint
paths between boundary stubs without a cycle. An odd number
of input stubs ensures a strand passes to the output. The
input-to-input caps form a noncrossing partial matching and
cannot enclose a through strand. Remove innermost caps
successively, leaving the through strands. Give these an
exposed matching with one singleton and reinsert the caps
by the preceding insertion construction. This gives an
exposed input from which the same edge sequence is legal.
Indeed, a cycle in a prefix would remain in the complete
concatenation, contrary to the construction. All cut occupancies
are unchanged and have at least three stubs. The new walks
therefore avoid the single-stub states, a proper restriction
of the primitive component. Each new walk, counting local edge
choices, has at most a fixed number of preimages, bounded by
the number of original input matchings. Taking exponential
growth rates and using strict Perron monotonicity for a proper
principal submatrix proves the last assertion.
\end{IEEEproof}

\subsection{Eliminating enclosed singletons at arbitrary charge}

The last argument in Theorem~\ref{thm:balance} gives a smaller
finite comparison even outside the balanced component. Let
$d=|q(S)-p|$. A column with no endpoint preserves $d$.
Starting from an empty cut, a tail has $q=0$ or $2p$.
A column with one endpoint changes the degree sum by $+1$
or $-1$, so a one-singleton state has
$q\in\{-1,1,2p-1,2p+1\}$. Thus the only possible competing
values are $d=1$ at every width and $d=2$ at odd widths.

Let $B_d$ count the column choices introducing neither
endpoints nor closed cycles. Its states use nonempty
occupancies at deviation $d$
and all their noncrossing matchings with $(p+d)\bmod2$
exposed singletons and no enclosed singleton. Allow even
unreachable states in these upper bounds. For an odd number
of occupied stubs the cap-removal argument works regardless
of charge. It replaces the initial matching of any legal walk
by an exposed one without changing the columns. Counting
walks of length $h$ therefore bounds the original number by
a width-dependent constant times the sum of entries of
$B_d^h$. For an even number of occupied stubs inclusion alone
suffices. Taking $h$th roots gives an upper bound $\rho(B_d)$
on the spectral radius of the corresponding competing sector.
For $d=0$ Theorem~\ref{thm:balance} identifies $B_0$ with the
primitive component itself.

\begin{corollary}\label{cor:wide}
The two conclusions of Theorem~\ref{thm:criterion} hold at
odd and even widths, respectively, for every $3\le m\le19$.
\end{corollary}

\begin{IEEEproof}
For widths thirteen through nineteen Table~\ref{tab:wide}
certifies $\rho(B_0)>\max_{d>0}\rho(B_d)$ over the relevant
deviations. Theorem~\ref{thm:balance} handles the remaining
balanced states. This verifies the hypotheses of
Theorem~\ref{thm:criterion}.

\begin{table}[t]
\centering
\caption{Wider strips. Lower bound for the balanced radius
and upper bounds for competitors. All bounds are scaled by
$10^5$. A dash indicates an absent sector.}
\label{tab:wide}
\begin{tabular}{rrrrr}
\toprule
$m$ & $|B_0|$ & Lower, $d=0$ & Upper, $d=1$ & Upper, $d=2$\\
\midrule
13 & 31\,887 & 8\,942\,619 & 8\,136\,932 & 6\,889\,395\\
14 & 49\,625 & 12\,772\,013 & 12\,394\,949 & ---\\
15 & 225\,970 & 19\,347\,544 & 17\,819\,636 & 15\,422\,160\\
16 & 349\,998 & 27\,743\,744 & 27\,016\,428 & ---\\
17 & 1\,642\,751 & 41\,884\,158 & 38\,942\,821 & 34\,271\,492\\
18 & 2\,535\,077 & 60\,228\,408 & 58\,830\,859 & ---\\
19 & 12\,190\,980 & 90\,709\,601 & 84\,984\,626 & 75\,781\,781\\
\bottomrule
\end{tabular}
\end{table}

For odd $m$, the extreme deviation $(m+1)/2$ has zero
transfer. Its only possible sign would require next charge
$p+(m+1)/2$, greater than the number of odd rows. Hence
checking $d\le\lfloor m/2\rfloor$ suffices.
The independent implementation \texttt{wide.cpp} encodes each
cut by vacancies, matched parentheses and at most one singleton
at parenthesis depth zero. At a vertex the two adjacent slots
for north and west become the slots for east and south. Two
vacancies open a pair. One occupied stub continues in either
direction. Two occupied stubs join their remote partners unless
they are already paired. The last row forbids a south exit.
The Python and bracket representations agree entry by entry on
widths three through eight, with $10\,730$ nonzero entries checked.

For each $B=B_d$, start with $x_i=2^{81}$. In each of
48 rounds put $y=Bx$, $a=\max x_i$, $b=\max y_i$, and
$s=1$ for $d=0$ or $s=1+\lfloor b/a\rfloor$ otherwise.
Take the least $t\ge0$ with $b+as<2^{82+t}$ and update
\[
 x_i\gets 1+\lfloor(y_i+s x_i)/2^t\rfloor.
\]
At the final positive vector, apply the same ratio inequalities
as in Table~\ref{tab:sectors}. The shifts affect only the
choice of test vector. At most two choices per vertex imply
$y_i\le2^{82+m}$, so unsigned 128-bit integers suffice even
after scaling for the comparisons. The table contains integer
bounds rounded outwards.
\end{IEEEproof}

\section{Application to Hamiltonian cycles on cylinders}
\label{sec:cylinder}

Let $N_m(n)$ and $C_m(n)$ count noncontractible and
contractible Hamiltonian cycles of the labeled graph
$P_m\times C_n$, $n\ge3$, respectively. A cycle is
noncontractible when it winds around the cylinder. Put
$\lambda_d=\rho(B_d)$, retaining the width implicitly.
We first establish a period statement without computation.

\begin{figure}[t]
\centering
\begin{tikzpicture}[x=.56cm,y=.45cm,font=\footnotesize,
 wire/.style={path edge}]
\foreach \off in {0,-5.2}{
 \begin{scope}[shift={(0,\off)}]

 \foreach \x in {-.5,5.5,11.5}{
  \draw[cut line] (\x,.65)--(\x,-2.65);
 }
 \foreach \x in {0,...,11}{
  \foreach \y in {0,-1,-2}{\fill[black] (\x,\y) circle (\VertexRadius);}
 }
 \end{scope}
}
\node[black,anchor=west] at (-.65,1.2) {Winding cycle};
\foreach \x in {0,2,...,10}{
 \draw[wire] (\x,0)--(\x,-2)--++(1,0)--++(0,2);
}
\foreach \x in {1,3,7,9}{\draw[wire] (\x,0)--++(1,0);}
\foreach \x in {-1,5,11}{\draw[wire] (\x,0)--++(1,0);}
\node[black,anchor=west] at (-.65,-4) {Contractible cycle};
\foreach \x in {0,6}{
 \begin{scope}[shift={(\x,-5.2)}]
 \draw[wire] (0,0)--(5,0)--(5,-2)--(4,-2)--(4,-1)--(3,-1)
 --(3,-2)--(2,-2)--(2,-1)--(1,-1)--(1,-2)--(0,-2)--cycle;

 \end{scope}
}
\end{tikzpicture}
\caption{Two periods of the lift of $P_3\times C_6$. Dashed
lines delimit copies. Above, the winding path continues across
the seams. Below, one cycle finishes in each period.}
\label{fig:cylinder}
\end{figure}
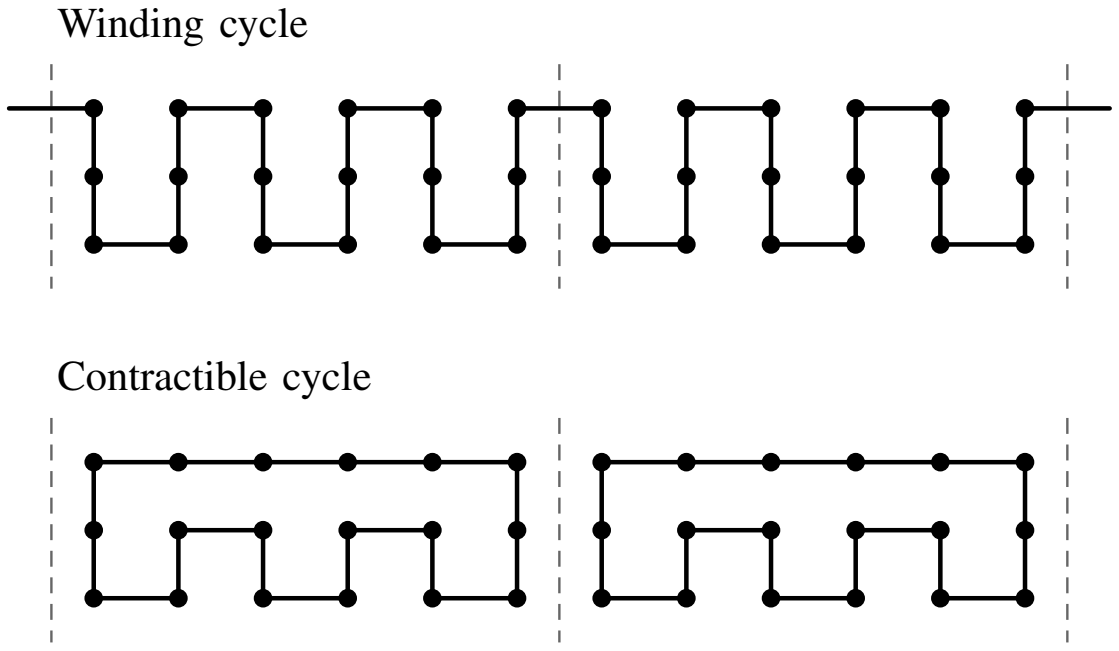

\begin{theorem}\label{lem:near}
For every $m\ge3$ and $0<d<m/2$, $B_d$ is irreducible
of period two. When $m=2d$, $B_d$ is a disjoint union
of directed two-cycles.
\end{theorem}
\begin{IEEEproof}
The alternating sum on the vacancies is $\pm d$. We show
that a cut can be taken to one with exactly $d$ vacancies,
all of one parity, using only exchanges and creations of
new arcs. We call the latter cuts minimal in vacancies.

\emph{Reducing the vacancies.} As long as odd vacancy runs
of both signs occur, use the procedure of
Theorem~\ref{thm:balance}. The number of vacancies decreases
after finitely many steps, by the same distance argument.
When only one sign occurs there are exactly $d$ odd runs.
Pair off all even runs internally. If some odd run has at
least three positions, choose it as a pivot. Replace its
first three zeros by $101$, using two vertical edges and
outgoing stubs at the ends. Pair off the remainder of this
run. For every odd run above the pivot leave the bottom
vacancy to exchange downwards, and below it leave the top
vacancy to exchange upwards. Pair the rest internally.
There is no competition for an occupied neighbor because
the pivot needs none.

Otherwise every odd run is a single vacancy. Exchange these
all downwards if the last is not at the bottom, or all
upwards if the first is not at the top. If both extremes
are vacancies of these singleton runs, two successive such
positions have gap at least four. Indeed their gaps are
even, and all gaps two would give $m=2d-1$. Exchange the
two groups towards that gap. All moves are disjoint and the
result is minimal in vacancies. All arc creations, including
$000\to101$, can be reversed from a suitable matching by
the insertion argument in Theorem~\ref{thm:balance}. The
created pair is consecutive in the occupied order.

\emph{Moving the vacancies.} A minimal mask with even
vacancies can shift all of them up one row. From an odd
mask, move an individual vacancy up two rows whenever the
target odd position is free. Shift earlier vacancies down
and this and later vacancies up. Then reverse the other
moves while continuing the chosen one upwards. The original
gap to the preceding vacancy, if present, was at least four,
so both sets of exchanges are disjoint. Repetition reaches
the mask with vacancies $1,3,\ldots,2d-1$. Exchanges are
reversible and preserve the occupied order.

\emph{Changing the matching.} On $k=m-d$ ordered occupied
stubs implement any $E_i$, $1\le i<k$, when its inputs
are distinct components. If $m\ge2d+2$, arrange $d$ blocks
$01$, a block $11$ for the selected stubs, and $m-2d-2$
extra ones. Place $a=\min(i-1,d)$ blocks $01$ first,
then $i-1-a$ extra ones, then $11$, then the remaining
blocks and extra ones. All vacancies lie in odd positions.
Exchange each $01$ and back while joining and recreating
the selected pair in the two columns. Return to the original
mask by reversed exchanges.

If $m=2d+1$, use vacancies in every even row. The selected
stubs occupy the ends of $101$. Join them by the vertical
path through all three positions, giving $000$, and reverse
to create a fresh pair. Above this triple exchange each
$10$ and below it each $01$, reversing in the second column.
Thus the full-cut matching argument of
Theorem~\ref{thm:balance} applies to the $k$ ordered stubs
in all cases. Together with reversed vacancy reduction this
proves irreducibility. The sign of the vacancy sum alternates,
and an exchange step and its reverse give period two.

Finally if $m=2d$ the masks alternate between the odd and
even rows. Every row must use one vertical edge. The unique
perfect matching of the column preserves the stub order and
the matching, proving the last assertion.
\end{IEEEproof}

Write $e_d=1$ for $d=0$ and $e_d=2$ otherwise.
Let $N_{m,d}(n)$ and $C_{m,d}(n)$ denote the counts at
deviation $d$ on the periodic seam. We first give the
asymptotics separately at every deviation.

\begin{theorem}\label{thm:individual}
Fix $m\ge3$ and $0\le d<m/2$. Along multiples of $e_d$,
put $k=m-d$. For some $b_{m,d}>0$ in the even case,
\begin{align*}
 k\text{ odd}:&\quad N_{m,d}(n)\sim e_d\lambda_d^n,
 \quad C_{m,d}(n)=0,\\
 k\text{ even}:&\quad C_{m,d}(n)\sim b_{m,d} n\lambda_d^n,
 \quad N_{m,d}(n)=0 .
\end{align*}
Both counts vanish outside this progression and at $2d=m$.
\end{theorem}
\begin{IEEEproof}
Unwrap the cylinder by repeating its columns in both
directions. A simple closed curve in an annulus has winding
number zero or $\pm1$ by the Jordan curve theorem. Its
crossing parity at a seam therefore distinguishes the cases.
The lift of a winding Hamiltonian cycle is a doubly infinite
path. A contractible one lifts to disjoint translates of a
finite cycle. Charge alternation forces $d=0$ for odd $n$.
For even $n$ both signs must occur when $d>0$, requiring
$d\le\lfloor m/2\rfloor$. The number of occupied stubs has
parity $p+d\equiv k\pmod2$. At $m=2d$ the forced transitions
give $d\ge2$ disjoint zigzags around the cylinder.

\emph{A word with few through strands.}
A word specifies actual column choices and their cut states.
Its rank is the number of through strands of the slab obtained
by forgetting the input matching. A no-completion word with
odd occupancy has rank at least one by parity. With positive
even occupancy and paired input it has rank at least two,
since pairing all incoming stubs internally would force a
cycle when the input matching is attached. Rank cannot
increase when more columns are added on either side.

Fix a minimal-vacancy mask with $k$ stubs. Start from its
adjacent matching $a$ with the last stub single if necessary.
Apply $E_2,E_4,\ldots$ through the last even index below $k$,
using Theorem~\ref{lem:near} or the full-cut construction
for $d=0$. Each operation joins distinct components, consumes
two previously untouched through strands and recreates the
pair on the output side. All other stubs are routed in order.
Return to $a$ by irreducibility. Take a positive-length return
also when the list is empty. The resulting fixed word $W$
has rank one for odd $k$ and two for even $k$.

Avoiding $W$ has strictly smaller exponential rate in $B_d$.
Indeed pass to the graph of consecutive edge blocks of length
$|W|-1$, or the original graph for a one-edge word. It is
irreducible and has the same growth rate since a walk just
records overlapping windows. Forbidding $W$ deletes one
edge. Strict Perron comparison gives the assertion.

\emph{Odd $k$.} In the infinite lift, the portions left of
each cut pair the stubs except for one exposed strand going
to minus infinity. This determines a unique term of
$\operatorname{tr}(B_d^n)$. Conversely a closed walk visiting
$W$ has no finite cycle in its lift since such a cycle would
be rejected at its last vertex. Each remaining component
downstairs must wind and its lift must traverse $W$. There
is room for just one. At the end of $W$ its internal output
caps and sole through strand force the matching, so the
record is unique. No cyclic division is made since the seam
is labeled. Walks missing $W$ are exponentially negligible,
and Perron--Frobenius gives the trace asymptotic
$e_d\lambda_d^n$.

\emph{Even $k$.} In the actual lift all stubs are paired on
the left. There is one completion per period, at the last
vertex of a translated cycle in column and row order. Let
$T$ count the no-completion columns and $J$ the columns with
exactly one completion. Upon completion remove that component
and continue processing the column. Include the empty state
when $d=p$. It has no incoming transition in $T$, so it
does not change the nonzero spectrum. With a fixed marked
column, $\operatorname{tr}(JT^{n-1})$ counts candidate
records. We must exclude persistent strands in the lift.

Consider the $R$ unmarked columns on either side of the mark,
with $2R<n$. Require a full occurrence of $W$ on each side
and choose the nearest such occurrence on each. Within each
occurrence cut its two through strands, assigning its caps
to their respective sides. These abstract cuts are used only
to test connectivity. The unmarked region between them away
from the mark has two through strands. Otherwise attaching
its input pairing would force a completion. They preserve
order by planarity. Thus validity is determined by the two
windows and the mark. The region containing the mark has
either two through strands, giving persistent strands, or
none. In the latter case all components of the lift are
finite. The paired output at the abstract cut forces the
matching afresh each period, so the recorded matchings are
the true ones. Exactly one completion gives a single cycle
downstairs.

For fixed $R$ the number of valid window records, divided
by $\lambda_d^n$, has a limit on the stated progression.
Indeed each admissible choice of the windows and mark leaves
a single entry of $T^{n-2R-1}$. Its normalized limit exists
by irreducibility and period $e_d$ on the nonempty states,
with a possible transient initial empty state. The omitted
records have normalized count $O((\gamma/\lambda_d)^R)$
for some $\gamma<\lambda_d$, uniformly in $n>2R$.
This follows by bounding the deficient window by the
word-avoidance estimate and the other unmarked columns by
$O(\lambda_d^{n-1-R})$. Consequently the normalized valid
count has a limit as well.

For positivity start with the matching $c$ obtained just
after the even-indexed operations above. It pairs 1 with
$k$ and has adjacent pairs between them. Apply
$E_1,E_3,\ldots,E_{k-1}$. Only the last join completes a
cycle. The output is $a$ and the entire block has rank
zero. This includes $k=2$, when an empty intermediate cut
is possible. Any unmarked return from $a$ to $c$ supplies
a valid periodic record, because the block forces the
matching and prevents persistent strands. All prescribed
operations have even length, and the Perron lower bound for
these returns gives a positive normalized limit. Finally the
marked column has $n$ possible positions. This proves the
even case.
\end{IEEEproof}

For even $n$ sum Theorem~\ref{thm:individual} over the
appropriate parity of $k$. In particular the exponential
base in each class is the maximum of its $\lambda_d$,
and the leading coefficients of all tied maxima add.
This prescription applies at every width, independently
of any conjecture on spectral ordering.

\begin{theorem}\label{thm:cylinder}
For every fixed $m\ge3$, as $n$ tends to infinity through
odd values,
\begin{align*}
 m\text{ odd}:&\qquad N_m(n)\sim\lambda_0^n,\quad C_m(n)=0,\\
 m\text{ even}:&\qquad C_m(n)\sim b_m n\lambda_0^n,\quad N_m(n)=0
\end{align*}
with $b_m>0$. For $3\le m\le19$ the following also hold
along even $n$:
\begin{align*}
 m\text{ odd}:&\quad N_m(n)\sim\lambda_0^n,\quad
 C_m(n)\sim b_m n\lambda_1^n,\\
 m\text{ even}:&\quad C_m(n)\sim b_m n\lambda_0^n,\quad
 N_m(n)\sim 2\lambda_1^n .
\end{align*}
In these widths write $R_n$ for the rectangular cycle count
and set $h=1$ at even width, $h=2$ at odd width. Along
multiples of $h$,
\[
 \lim_{n\to\infty}\frac{R_n}{R_{n-h}}
 =\lim_{n\to\infty}\frac{C_m(n)}{C_m(n-h)}
 =\lambda_p^h .
\]
\end{theorem}

Thus at widths 3 through 19 we obtain the asymptotic
predictions of \cite[Conjecture 1]{cylone} and
\cite[Conjectures 1 and 2]{cyltwo}.
\begin{IEEEproof}
Only $d=0$ contributes for odd circumference. For even
circumference, \texttt{wide.cpp} with arguments 3 and 19
verifies $\lambda_0>\lambda_1$ and
$\lambda_d<\lambda_{d\bmod2}$ for $2\le d\le\lfloor m/2\rfloor$
at these widths. Apply Theorem~\ref{thm:individual} and set
$b_m=b_{m,p}$. Rectangular cycles have unmarked interior
transfer $B_p$ between an initial and final column.
Both admit the two-stub cut at rows one and $m$ by a
vertical path. At odd width only even lengths occur.
The Perron theorem gives the stated ratio on admissible
lengths.
\end{IEEEproof}

\subsection{A uniform bound for large charge deviations}
\label{sec:far}

The number of competing sectors on a cylinder grows with width.
The following bound removes the outer part of the comparison
at once. The small deviations, including the comparison of
$\lambda_0$ and $\lambda_1$, require other arguments.

\begin{theorem}\label{thm:far}
For $m\ge18$ and $d\ge m/3$,
\[
 \lambda_d < (11/8)^m < \min(\lambda_0,\lambda_1).
\]
\end{theorem}

\begin{IEEEproof}
Forget connectivity and allow every degree-two filling of three
successive columns with a prescribed incoming mask. We bound
the largest row sum of $B_d^6$ by treating two such groups of
three. Color vertices alternately. At a vertex of one color
retain the west and north edge indicators and complement the
east and south indicators. Reverse this convention at the
other color. The transformed binary variables agree across
each shared edge and satisfy $W+N=E+S$. Choose the color
convention so that most incoming horizontal indicators are
ones. More precisely, use uncomplemented odd rows on the
first cut if $q=p+d$ and uncomplemented even rows otherwise.
As $q$ alternates, horizontal sums on successive cuts alternate
between $\lceil m/2\rceil+d$ and $\lfloor m/2\rfloor+d$.

Fix the west bit $w$ in a row of three vertices. Index north
and south triples by integers $i,j$ with the leftmost bit
least significant. Starting at $h_0=w$, set
$h_t=h_{t-1}+i_t-j_t$ for $1\le t\le3$, where $i_t,j_t$
are the bits in column $t$. The matrix $A_w(i,j)$ is zero
unless every $h_t$ is binary, in which case it is
$4^{h_1+h_2}$. Thus the east bit is free, and the two
internal cuts together give every filling exactly the same
weight $4^{m+2d}$. The sum of these weights is one entry of
the product of the $m$ row matrices, since the top and bottom
triples are fixed by the absent exterior edges.

Let $D$ be diagonal with entries $(40,44,72,80,125,140,230,250)$.
For $b_w=27-w$ the following positive vectors certify
$\|D A_w D^{-1}\|_2<b_w$:
\begin{align*}
 v_0&=(70,52,82,7,44,10,15,1)^{\mathsf T},\\
 v_1&=(9,28,18,14,7,11,5,2)^{\mathsf T}.
\end{align*}
Indeed $A_w^{\mathsf T}D^2 A_w v_w<b_w^2D^2v_w$
entrywise. Apply the positive-vector upper bound to the
Gram matrix of $D A_w D^{-1}$ using $D v_w$. These sixteen
integer inequalities are checked in \texttt{Far.lean}.

The diagonal factors in the two three-column products cancel.
For even width each top triple equals the bottom one.
For odd width they are complements and exchange roles in the
next group of three. In the two west masks together exactly
$m+2d$ bits are ones. Although the second mask varies with the
first filling, its sum and the exterior triples are fixed.
Submultiplicativity therefore gives
\[
 \lambda_d^6\le \|B_d^6\|_\infty
 \le 27^{m-2d}26^{m+2d}4^{-2m-4d}.
\]
At $d\ge m/3$ the right side is at most
$(27\cdot26^5/4^{10})^{m/3}<(11/8)^{6m}$.

For the reverse comparison stack a balanced ten-row block
above a block of width $r$, omitting all edges across their
interface. The upper block has even width and no singleton,
so the product states have the lower block's deviation and
preserve exposure. The tensor product of the two transfers
is entrywise dominated on those states. Thus, writing the
width explicitly, $\lambda_j(r+10)\ge\lambda_0(10)\lambda_j(r)$
for $j=0,1$. The integer bounds from \texttt{wide.cpp} give
$\lambda_0(10)>26.9>(11/8)^{10}$ and lower bounds for the
minimum at $r=8,\ldots,17$ in order
\[
 11.8,\ 16.7,\ 25,\ 37,\ 56,\ 81,\ 123,\ 177,\ 269,\ 387.
\]
Multiplying each by $26.9$ exceeds $(11/8)^{r+10}$.
This establishes the base cases 18 through 27. Iteration
in steps of ten completes the proof.
\end{IEEEproof}

\subsection{When the width grows}
\label{sec:bridge}

Write $C(a,b)$ for the rectangular cycle count and put
$\mu=\sup_{a,b\ge2} C(a,b)^{1/(ab)}$. The following comparison
connects fixed-width spectra to the two-dimensional growth
constant. Here the deviation may grow with the width.

\begin{theorem}\label{thm:bulksectors}
For $m\ge3$ and every deviation $0\le d\le\lfloor m/2\rfloor$,
\[
 \lambda_d(m)^2 < \lambda_0(2m) \le \mu^{2m}.
\]
If $d=d(m)=o(m)$, then
$\lambda_{d(m)}(m)^{1/m}\to\mu$.
\end{theorem}
\begin{IEEEproof}
At even height $h$, deleting the initial and terminal
columns from the transfer description of a rectangular cycle
leaves a walk in $B_0(h)$. Conversely the initial and final
vectors are nonzero, as witnessed by a two-column cycle.
Primitivity gives $C(h,n)^{1/n}\to\lambda_0(h)$. In particular
$\lambda_0(h)\le\mu^h$.

Stack two walks at height $m$ whose initial signed excesses
$q-p$ agree. Reflect the lower walk top to bottom. Equal
signs persist at every step, and the two excesses cancel
because rows $i$ and $2m+1-i$ have opposite parities.
When there is one singleton in each half, pair them across
the interface. Exposure makes this pairing noncrossing.
The two original states can be recovered by cutting the
unique cross pair, if present. Every pair of transitions
extends to a balanced transition with no vertical edge
between halves. The cross pair, when present, simply follows
the two continuing singletons.

Let $T$ be the matrix of these transitions on the resulting
states, padded by zeros to the size of $B_0(2m)$. There are
no multiplicity losses since the two columns are recoverable.
If $W$ counts length-$k$ walks at deviation $d$, then the sum
of entries of $T^k$ is between $W^2/2$ and $W^2$, by grouping
walks by initial sign. Taking $k$th roots gives
$\rho(T)=\lambda_d(m)^2$.
Furthermore $T\le B_0(2m)$ with strict inequality somewhere.
For example, take a full cut with a noncrossing perfect
matching in which positions $m,m+1$ are not paired. One
can use the adjacent pairing for even $m$, and for odd $m$
nest the two pairs on $m-1,\ldots,m+2$. Joining the middle
two positions vertically and passing all others straight
gives a transition omitted from $T$. Strict Perron comparison
proves the first assertion.

For the lower bound put $r=2d+p$. In a block of height $r>0$
occupy the odd rows and pair the occupied stubs consecutively,
leaving the final one exposed if necessary. Shift the first
$d$ stubs down one row simultaneously, pass any remaining
stub straight, then reverse the shifts. This two-step return
alternates charges $p+d,p-d$. Stack this fixed walk below
any balanced walk of even height $h=m-r\ge2$. No joining
edge is needed, so $\lambda_d(m)\ge\lambda_0(h)$.
For $r=0$ the inequality is equality.

Finally $\lambda_0(h)^{1/h}\to\mu$ through even heights.
Indeed any positive cycle count on $a\times b$ gives at least
$C(a,b)^4$ cycles on $2a\times2b$, joining horizontally and
then vertically at fixed corner squares. Tile the height $h$
with $\lfloor h/(2a)\rfloor$ such blocks and fill any residual
even height with a fixed cycle. Repeat horizontally at length
$2bk$ and join at prescribed corners. All joins are reversible.
Taking $k\to\infty$ gives
\[
 \lambda_0(h)\ge C(a,b)^{2\lfloor h/(2a)\rfloor/b}.
\]
Take $h$th roots and then the supremum over $a,b$.
As $r=o(m)$, the two bounds now agree in the limit.
\end{IEEEproof}

Thus even strict differences among the first few radii
disappear at the level of entropy per vertex. This does
not resolve the ordering of these radii at fixed width.

\section{The possible information laws at arbitrary width}
\label{sec:laws}

The component classification gives a finite decision rule
at every width. In particular we can describe what would
happen in the event of a spectral tie. No such tie is needed
in the computations above.

Fix $m\ge4$ and the parity of $n$. Let $A$ be the color of
the first endpoint in the ordering of Section~\ref{sec:info}.
Use white for even row plus column. Both $X$ and $Y$ determine
$A$, since the area specifies whether the two colors agree.
Retain both values of $A$ for even area and only white for
odd area. Put $z=\lambda_p$ and, for each retained color $a$,
define
\[
 u_a=\begin{cases}
 \lambda_1 & m\text{ even},\\
 \lambda_0 & m\text{ odd},\ a\text{ white},\\
 \lambda_2 & m\text{ odd},\ a\text{ black}.
 \end{cases}
\]
Write $H_a$ for the count in this color class and $I_a$
for mutual information under the corresponding conditional law.

\begin{theorem}\label{thm:laws}
As $n$ grows along the chosen parity, the following hold
with positive constants $c_a$ and finite constants $d_a$:
\begin{align*}
 u_a>z:&\quad H_a\sim c_a u_a^n,\quad I_a\to0,\\
 u_a<z:&\quad H_a\sim c_a n z^n,\quad
 I_a=\log_2 n+d_a+o(1),\\
 u_a=z:&\quad H_a\sim c_a n^2 z^n,\quad
 I_a\to \log_2 e-1.
\end{align*}
The first case gives exponentially fast convergence to a
product law at opposite ends. In the second the gap has a
bounded mean. In the third the two column positions divided
by $n$ converge to the order statistics of two independent
uniform variables on $[0,1]$. The unconditional law satisfies
\[
 I(X;Y)=\mathsf H(A)+\sum_a\Pr(A=a)I_a.
\]
\end{theorem}
\begin{IEEEproof}
The last identity follows by the chain rule. We establish
the transfer estimates needed for the other assertions.

\emph{Tail phase.} A tail of length $\ell$ before the
endpoint column has signed excess $-(-1)^\ell p$. Its
nonempty state space is $B_p$. The vertical path with two
stubs in rows one and $m$ seeds this irreducible matrix.
Consequently $z^{-\ell}z_\ell$ tends exponentially to
a nonnegative row $b_{\ell\bmod 2}$, positive on the
corresponding nonempty phase. For $p=0$ the phases agree.
An endpoint in row $i$ changes the outgoing excess to
$(-1)^\ell p-(-1)^{i-1}$. This gives exactly the deviations
in $u_a$. The analogous calculation from the right uses
the color in the reflected rectangle. For odd $m$ that
local color equals $a$ since either both dimensions are odd
or reflection swaps the opposite colors.

\emph{Middle phase.} Allow every matching with one singleton
at the given deviation, including enclosed ones. The exposed
block is $B_d$, where $u_a=\lambda_d$. Enclosed states have
strictly smaller radius. Indeed the cap-removal argument
in Theorem~\ref{thm:balance} converts any walk staying enclosed
to an exposed walk with the same columns and bounded
multiplicity. Its image must avoid the rank-one word $W$
of Theorem~\ref{thm:individual}. Regardless of the input,
the sole surviving through strand of that word would be
exposed at the output. Strictness now follows by word
avoidance. Exposure is preserved, so the Perron eigenvalue
is simple, with its negative the only other peripheral
eigenvalue when $d>0$. In that case the whole matrix
alternates between the signs of the excess. Multiplying
coordinates of one sign by $-1$ conjugates the matrix to
its negative. Thus on the allowed input and output phases
its normalized powers tend exponentially to $e_d$ times a
single Perron outer product. Transient states are included
in these Perron vectors.

For $g\ge1$ substitute this estimate into
$z_\ell D_i U^{g-1} F_j z_r^{\mathsf T}$ from
Section~\ref{sec:sectors}, restricting $U$ to the indicated
deviation. The outgoing excess at the right endpoint
viewed from the right equals $(-1)^{g-1}$ times that at
the left endpoint, by the color rule and
$\ell+r+g=n-1$. Hence the allowed phases impose no further
restriction. Absorbing fixed factors in the functions below,
we obtain
\begin{equation}
 \frac{N_{\ell,r,(g,i,j)}}{z^{\ell+r}u_a^g}
 = f(\ell,i)h(r,j)+O(\theta^g),
 \label{eq:phases}
\end{equation}
where $0<\theta<1$. Set each marginal factor to zero for
an inadmissible local color. Both factors are bounded and
converge exponentially to two-periodic limits in their
depths. The left side for $g=0$ is bounded as well.

\emph{Positivity.} We exhibit nonzero factors even for
arbitrarily long tails of even length. At even width take
a full adjacent tail matching and terminate the incoming
strand in the first or last row, passing the rest straight.
At odd width for a white endpoint take the adjacent tail
matching on rows $2,\ldots,m$ and start a strand in row one.
For a black endpoint use the adjacent matching on rows
$4,\ldots,m$. Join the endpoint in row two to row one,
which exits horizontally. Join row three to row four, using
the incoming stub in row four and an outgoing stub in row
three. Pass rows five onwards straight through. Each input
is in the required phase, and each output singleton is exposed.
For the right factor use these constructions in reverse.
On any resulting odd list of stubs the reflected matching
can be joined to an exposed matching to form a single path.
Indeed the displayed outputs have adjacent pairs with the
singleton at one extreme. Put the other singleton at the
opposite extreme and pair the rest consecutively.
This gives positive coordinates on the irreducible block.
The same examples work at every sufficiently large even
depth by tail positivity.

\emph{Strict inequalities.} When $u_a>z$, after division by
$u_a^{n-1}$ equation~\eqref{eq:phases} gives summable product
weights $(z/u_a)^\ell f(\ell,i)$ and $(z/u_a)^r h(r,j)$.
The total error is exponentially small by the same summation
as in Theorem~\ref{thm:criterion}. This proves the first case,
including the entropy conclusion.

When $u_a<z$, use both tail limits first. For fixed $g,i,j$
and $t=\ell\bmod2$, the weights divided by $z^{n-1}$
converge to a function of $(g,i,j,t)$ with an error
$O((u_a/z)^g(\theta^\ell+\theta^r))$, increasing $\theta$
if necessary. Here $r\bmod2$ is determined by $n,g,t$.
This includes $g=0$ with the row tie rule. The limiting
weights have an exponential gap tail and positive sum by
\eqref{eq:phases} at large fixed $g$ of suitable parity.
Each mark has $n/2+O(g+1)$ possible translations. Thus the
normalized law is within $O(1/n)$ in total variation of a
fixed mark law followed by a uniform translation of the
specified parity, with inadmissible end effects discarded.
Each marginal entropy and the joint entropy equal
$\log_2(n/2)$ plus a constant and $o(1)$, using the same
tail truncation as in~\eqref{eq:constant}. Summing the gap
bound also gives bounded mean.

\emph{Equality.} Replace $f$ and $h$ by their periodic limits
in~\eqref{eq:phases}. After scaling by $z^{n-1}$ the summed
error is $O(n)$, including $g=0$. The main mass is of order
$n^2$. Group depths into consecutive pairs. Each endpoint
now has a block index and a decoration consisting of its row
and depth parity. Up to $O(1/n)$ in total variation, the
two decorations have independent fixed laws independent of
the indices. The indices are uniform on
$\{(s,t):s,t\ge0,\ s+t<L\}$, $L=\lfloor n/2\rfloor$,
since the partial diagonal blocks cost only $O(n)$ weight.
Reflecting the second index gives the asserted order
statistics. The joint index entropy is
$2\log_2 L-1+o(1)$. Either marginal assigns mass
$2(L-s)/(L(L+1))$ at $s$. Its entropy by Riemann summation
is $\log_2 L-1+(\log_2 e)/2+o(1)$.
The decorations cancel in mutual information and the
total variation error costs $O((\log n)/n)$ in entropy.
Subtraction proves the third case.
\end{IEEEproof}

\subsection{An equality case on two rows}
\label{sec:ladder}

A ladder realizes the third law directly, although the
preceding transfer proof assumed $m\ge4$. The paired tail
passes straight through, and the single crossing alternates
rows deterministically. Both rates are one.

For distinct endpoint columns, every cut outside the endpoints
has two crossings by connectivity and degree parity. Every
cut separating the endpoints has one crossing. Thus the
outside ladders are forced, and the interior crossing changes
row at each ordinary column. For a given first endpoint row
these rules force the second endpoint row, giving exactly
one path per opposite-color pair. In a common column only
the two extreme columns permit the vertical endpoint pair.
Each gives one path, obtained by deleting an end rung of
the perimeter. Consequently for $n\ge2$
\[
 H_2(n)=2\binom n2+2=n^2-n+2.
\]
Except for the two common-column pairs, conditioning on
the left color leaves a uniform ordered pair of distinct
columns. The rows are then determined locally. The same
triangle calculation gives $I_a\to\log_2 e-1$. Both colors
have limiting probability one half, so $I\to\log_2 e$.

In fact put $L=H_2(n)$ and
\[
 S=2\sum_{j=1}^{n-1} j\ln j+n\ln n-(n-1)\ln(n-1).
\]
In column $x$ each first endpoint has $n-x$ possible
partners in later columns. The top row has one additional
partner at each extreme. Thus $S$ is the sum of each
marginal count times its natural logarithm, using
$0\ln0=0$. The second endpoint gives the same sum.
The joint law is uniform, so
\[
 I=\frac{\ln L-2S/L}{\ln 2}
 =\log_2 e+\frac{5\log_2 n}{3n^2}+O(n^{-2}).
\]
For the expansion, Euler--Maclaurin summation applied to
$x\ln x$ gives
$S=(n^2-n+7/6)\ln n-n^2/2+O(1)$, the remainder bounded
using integrability of the fourth derivative on $[1,\infty)$.

\subsection{Sharp rates beyond three rows}
\label{sec:decay}

We next identify when the rare-color mechanism of
Theorem~\ref{thm:info} applies at larger odd widths.
Put $u=\lambda_0$, $z=\lambda_1$, $\tau=z/u$.

\begin{theorem}\label{thm:decay}
Let $m\ge5$ be odd, $\lambda_2<z<u$, and assume that
every eigenvalue apart from $u$ in the reachable balanced
one-singleton matrix has modulus less than $\sqrt{zu}$.
For positive constants $a_m,c_m$,
\begin{equation}
 I(X;Y)=
 \begin{cases}
 (a_m n+O(1))\tau^{n-1},& n\text{ odd},\\
 (c_m n^2+O(n))\tau^{n-1},& n\text{ even}.
 \end{cases}
 \label{eq:oddsharp}
\end{equation}
These conditions hold for $m=5,7,9,11,13,15$.
\end{theorem}
\begin{IEEEproof}
Condition first on a white left endpoint. Restrict the
middle matrix to reachable balanced states, since a tail
followed by an endpoint cannot enter an unreachable state.
This retains the full exposed block by irreducibility. Both local
endpoints must be white. In~\eqref{eq:phases} take
$\theta<\sqrt\tau$ for the middle power error. On the
allowed white coordinates $f,h$ are bounded away from zero.
Here is a direct check, including shallow depths.

At depth zero with endpoint in an odd row, start its strand
horizontally and use vertical pairs above and below with
horizontal exits. At any odd depth one can obtain an
adjacent matching with just one vacancy in any specified
even row $j$. In the first column use a vertical triple
centered at $j$ and vertical pairs elsewhere, exiting at
each segment's ends. Exchange the vacancy with a neighbor
and back as often as needed. For an even endpoint row $i$,
take $j\ne i$, terminate the strand in row $i$, exchange
the vacancy with an adjacent odd position, and pass the
others straight. Its former partner is exposed since the
matching was adjacent. At positive even depth, move a
neighboring even vacancy to the desired odd row in the
last tail column. Starting the endpoint there and passing
the others straight leaves an exposed singleton since the
number of stubs above it is even. These constructions give
positivity of the left factors. For each residue and row
the same transition has positive limiting tail weight.
Reflection of the limiting product along odd lengths gives the assertion on
the right as well. In particular, any exposed states needed
by the middle transfer are reachable, by irreducibility.

Put $s=n-1$ and let $Q$ be the product law proportional to
$\tau^{\ell+r} f(\ell,i)h(r,j)$ with normalizing sum $D$.
Define on these coordinates
\[
 R=\frac{N_{\ell,r,(g,i,j)}}{u^s\tau^{\ell+r}
     f(\ell,i)h(r,j)},\qquad g=s-\ell-r,
\]
taking $R=0$ for invalid pairs. Then $R$ is bounded,
$R-1=O(\theta^g)$ for $g>0$, and the conditional law
is $RQ/\mathbb E_Q R$. Both small-gap estimates follow
from the bounded normalized tail vectors and the fixed
central kernels. For any $\max(\theta,\tau)<b<\sqrt\tau$,
summing over the right depth gives
\[
 |\mathbb E_Q[R\mid X]-1|=O(\min(1,b^{s-\ell})).
\]
Indeed the sum up to $s-\ell$ is a geometric convolution
and the remaining terms have geometric tail. The square
has expectation $O(\tau^s)$ because $b^2<\tau$.
The right marginal obeys the same bound. Thus with
$\phi(x)=x\ln x-x+1$, the divergence identity of
Section~\ref{sec:sharp} yields
\[
 I_{\rm white}=(\mathbb E_Q\phi(R))/\ln 2+O(\tau^s).
\]
Here $\mathbb E_Q R=1+O(b^s)$, and multiplying the leading
term below by $1+O(b^s)$ changes it by $O(\tau^s)$.

For clarity we give the coefficient explicitly as a
convergent series. At fixed $g$ and parity $t$ of $\ell$,
replace the two normalized tail vectors by their phase
limits, also in $f$ and $h$. Write $J_{g,t}$ for the
resulting limit of
$\sum_{i,j}f(\ell,i)h(r,j)\phi(R)$ over allowed rows.
The other phase is fixed by $s-g-t$. Then
\begin{equation}
 \mathbb E_Q\phi(R)=\frac{\tau^s}{D}
 \left(\frac n2\sum_{g\in\mathbb Z}
 \tau^{-g}(J_{g,0}+J_{g,1})+O(1)\right).
 \label{eq:boundaryseries}
\end{equation}
Indeed the summand before taking limits is bounded for
$g\le0$ and $O(\theta^{2g})$ for $g>0$. Its difference
from the limit satisfies these same bounds multiplied
by $O(\xi^\ell+\xi^r)$ for some $\xi<1$. To see this
for large $g$, subtract the Perron projection in the
middle matrix first. The resulting expression for $R-1$
is bilinear in normalized tail vectors divided by the
two positive factors, with coefficient norm $O(\theta^g)$.
Its sensitivity to either tail vector is $O(\theta^g)$,
and $\phi'(R)=O(\theta^g)$. For bounded nonnegative
gaps use H\"older continuity of $\phi$ on a bounded
interval, increasing $\xi$ if needed. Negative gaps have
$R=0$. These bounds are summable after multiplication by
$(1+|g|)\tau^{-g}$. For each $g\le s$ the number of depth
pairs per phase is $n/2+O(1+|g|)$, and for $g>s$ it is
zero, still within that error. Summing gives
\eqref{eq:boundaryseries}. Its coefficient is positive
already from negative gaps. This proves the odd case.

For even $n$ the black class has $u_{\rm black}=\lambda_2<z$.
The bounded-gap summation in Theorem~\ref{thm:laws} gives
$H_{\rm black}=(B n+O(1))z^s$ for $B>0$ and
$I_{\rm black}=\log_2 n+O(1)$. Since
$H_{\rm white}=D u^s(1+O(b^s))$, the black probability
is $(Bn/D+O(1))\tau^s$. In the chain rule the term
$-\log_2 n$ in its negative log probability cancels
the $\log_2 n$ from $I_{\rm black}$. This yields
$c_m=(B/D)\log_2(1/\tau)$.

\emph{Certificates.} For the exposed block let $P=B_0^k$
and choose reference row $o$ with its only stub in row one.
Put $l_i=\min_j P_{ij}/P_{oj}$,
$h_i=\max_j P_{ij}/P_{oj}$. If $v$ is the positive Perron
vector, the stochastic matrix
$S_{ij}=P_{ij}v_j/(u^k v_i)$ has every row at least
$\min_i(l_i/h_i)$ times its reference row, entrywise.
Indeed $v_i/v_o\le h_i$ by the Perron equation.
Subtracting this common mass leaves an operator shrinking
the diameter of a vector of complex coordinates by a factor
at most $\Delta=1-\min_i(l_i/h_i)$. Consequently each
non-Perron eigenvalue $\alpha$ of $B_0$ satisfies
$|\alpha/u|^k\le\Delta$.

The script \texttt{mixing.py} computes $P$ exactly in batches
of 128 columns. It applies the sparse vertex layers to packed
identity columns using base $256^{1+\lfloor mk/8\rfloor}$.
There are at most $2^{mk}$ local histories, so no digit
can carry. For the following widths the reference row is
strictly positive. Here $U$ bounds $10^5 u$ from above,
$Z$ bounds $10^5 z$ from below and $D'$ bounds $10^6\Delta$
from above.
\begin{center}
\begin{tabular}{rrrrr}
\toprule
$m$&$k$&$U$&$Z$&$D'$\\
\midrule
5&10&416\,749&331\,910&54\,298\\
7&20&890\,894&752\,634&8\,831\\
9&24&1\,917\,045&1\,677\,213&28\,328\\
11&32&4\,137\,230&3\,703\,622&16\,551\\
\bottomrule
\end{tabular}
\end{center}
In each row $(D')^2 U^k<10^{12} Z^k$. The complement
bounds in Table~\ref{tab:sectors} handle enclosed states.
The comparisons with the $d=2$ sector and the displayed
bounds on $u,z$ come from \texttt{wide.cpp}. The scalar
inequalities are verified in \texttt{Mixing.lean}.
\end{IEEEproof}

\subsection{A sparse test of the same spectral condition}

At thirteen rows, the exposed block has $31\,887$ states.
The following common-mass bound uses only selected columns
of its power. Take $w>0$ with $Lw\le Bw\le Uw$, where
$B=B_0$. Write $D_w=\operatorname{diag}(w)$ and
$T=D_w^{-1}B^kD_w/U^k$. All row sums of $T$ lie between
$l=(L/U)^k$ and one. Suppose $c_j\le\min_i T_{ij}$ and
$c_j\ge0$. Write $s=\sum_j c_j$. Unexamined columns
may simply use $c_j=0$.

Let $q>0$ be the right Perron vector of $T$, normalized to
have maximum one, and $a=\min q_i$. Its eigenvalue $r$
lies in $[l,1]$. Subtracting the common row $c$ when
comparing a maximizing and minimizing coordinate gives
\[
 l(1-a)\le r(1-a)\le 1-s-(l-s)a .
\]
Thus $sa\ge s+l-1$. The stochastic rows
$T_{ij}q_j/(rq_i)$ share mass at least $sa$, so the
previous diameter argument gives
\begin{equation}
 |\alpha/u|^k\le 2-l-s \qquad(\alpha\ne u).
 \label{eq:common}
\end{equation}

Specifically set $M=2^{40}$ and use 96 iterations
$w\gets\mathbf1+\lfloor(M-1)Bw/\max_i(Bw)_i\rfloor$
from $M\mathbf1$. At $m=13$, $k=16$, integer comparisons
give
\begin{align*}
 10^5 L&=8\,942\,618, &10^5 U&=8\,942\,620,\\
 10^5 z&\ge8\,134\,602, &Ml&\ge1\,099\,507\,693\,315.
\end{align*}
Rank columns by the product of $w_j$ and the corresponding
coordinate obtained with $B^{\mathsf T}$. Vertical reflection
permutes rows and columns simultaneously and preserves $w$.
The first 2\,112 orbit representatives cover 4\,214 columns
and give $Ms\ge585\,725\,680\,515$. Hence
\[
 M(2-l-s)\le513\,789\,881\,722<M(z/U)^8 .
\]
For the enclosed submatrix the same iteration as in
Table~\ref{tab:wide}, allowing the singleton only at positive
depth at both cuts, gives an upper bound $78.76354$ on
its radius. This proves the spectral hypothesis of
Theorem~\ref{thm:decay} at thirteen rows.

The implementation \texttt{minorize.cpp} treats sixteen
columns together. Start each with $V=2^{18}e_j$ and
a common scale $Q=2^{78}$. At each step take the least
$t\ge0$ with every entry of $BV$ below $2^{19+t}$ and set
\[
 V\gets\lfloor BV/2^t\rfloor,\qquad
 Q\gets\lfloor Q2^t/U\rfloor.
\]
Inductively $QV/2^{96}$ is a lower bound for the current
normalized column. The integer column products fit in 32
bits since there are thirteen binary layers. After $k$
steps round $Q/2^{96}$ down to a multiple of $2^{-60}$,
multiply by $\min_i V_i w_j/w_i$ and round down to a
multiple of $1/M$. This is the contribution $c_j$. All
rounding reduces certified mass.

At fifteen rows the exposed block has $225\,970$ states.
With $k=16$ we obtain
\begin{align*}
10^5 L&=19\,347\,540, &10^5 U&=19\,347\,546,\\
10^5 z&\ge17\,795\,115, &Ml&\ge1\,099\,506\,172\,148.
\end{align*}
The first $11\,376$ representatives cover $22\,752$ columns,
giving $Ms\ge536\,531\,619\,142$. Hence
\[
 M(2-l-s)\le562\,985\,464\,262<M(z/U)^8 .
\]
The enclosed block has $493\,283$ states and radius at most
$173.45856<\sqrt{Lz}$. Together with the charge bounds
$\lambda_2\le154.22160$ and $z\le178.19636<L$ this verifies
Theorem~\ref{thm:decay} at fifteen rows.

Here the initial scales are $V=2^{25}e_j$ and $Q=2^{71}$.
Divide the entries by 64, rounding down, after the first
seven layers of each matrix product. For the remaining eight
layers use the same additions. Normalize the resulting vector
to fewer than $2^{26}$ units per entry by a further right shift
of $t$ bits, updating $Q$ with $2^{t+6}$ in place of $2^t$.
To see that no sum overflows, ignore the connectivity tests.
For fixed west occupancies, the two numbers of completions
indexed by the north bit are updated backwards by copying
one entry and summing both. Equal incoming bits force the two
outgoing bits, while unequal incoming bits allow two choices.
Starting from $(1,1)$ the maximum after seven or eight layers
is therefore at most 34 or 55, respectively, by the Fibonacci
recursion. Both groups take inputs below $2^{26}$, so all sums
fit in 32 bits.

\section{Exact computation and path selection}
\label{sec:solver}
For prescribed endpoints the general solver uses the frontier
of Section~\ref{sec:aggregate} with degree one required exactly
at those two vertices. Sweeping along the longer dimension
minimizes the number of slots. At width $w=\min(m,n)$, a crude
state bound is $S=(w+2)^{w+1}$ from the possible labels.
Local branching is bounded, and canonical relabeling costs $O(w)$.
Thus $O(mnwS)$ elementary state operations suffice, treating integer
arithmetic as unit cost. Rolling counts require $O(S)$ records.
A count uses $O(mn)$ bits since the grid has fewer than $2mn$
edges. The practical cost depends strongly on width.

For a witness, save one predecessor and its outgoing edges for
each reachable state at each vertex. To implement enumerative decoding~\cite{cover},
retain every predecessor transition, giving $O(mnS)$ records.
At a state with count $c$, partition $[0,c)$ into consecutive
integer intervals of lengths equal to the counts of the predecessor
states, one interval per transition. Each interval represents a
disjoint set of histories. Starting with a rank in the final state,
choose the containing interval, subtract its left endpoint and
repeat backwards. Induction from the unique empty history gives
a bijection between ranks and complete edge sets. A uniform integer
in $[0,c)$ therefore selects an exactly uniform path for the
specified endpoints. Choosing endpoints uniformly among feasible
pairs would change the path distribution.

\subsection{Constructing a single path}

For full rectangles \texttt{construct.py} separates feasibility
from counting. It tests the characterization in~\cite{ips}
in constant word operations. We describe the implementation
to make the running time for a single witness explicit.

Traverse a line directly. For both sides at least two, orient the rectangle
with height $h\le w$ and order the endpoint columns $x\le u$,
using zero-based indices here. If $w\le7$, use a cached
reachability calculation. Otherwise apply the following rules.
\begin{enumerate}
\item If either exterior margin has at least three columns,
reflect if necessary to put such a margin on the left. Remove
the largest even number of columns at most
$\min(w-4,x-1)$. Recurse on the remainder. Its left corners
are not endpoints, so its topmost left vertical edge is forced.
Reattach the removed columns in two-column ladders, splicing
each perimeter into the path by exchanging facing vertical
edges for the two horizontal edges of their square.
\item Otherwise split after $c=\max(4,2\lfloor w/4\rfloor)$
columns. Both widths are at least four, and the endpoints
lie strictly away from the seam. If the left endpoint is
in row $y$, cross between columns $c-1,c$ in row
$(x+y)\bmod2$. The left subpath has oppositely colored ends.
The right subpath inherits the original compatibility
condition since $c$ is even. Join the two recursive paths
by this crossing.
\end{enumerate}
Removing an even band preserves color compatibility as well.
For height two, removal cannot turn an admissible vertical
pair into an interior vertical pair, and splitting produces
two pairs in distinct columns. For height three, removing
an even band preserves the colors and column differences
in the chosen orientation. In the split case the left
endpoint must be white. This follows from compatibility
for odd width and from the three-row obstruction in~\cite{ips}
for even width, since the gap is at least three. Both new
left endpoints are therefore white in their respective
rectangles, which excludes that obstruction in either piece.
Each call decreases the area. Terminal rectangles and removed
ladders partition the vertices, and the number of binary
splits is less than the number of leaves. Thus the algorithm
uses $O(mn)$ word operations and storage, including the
output. Each vertex stores the bitwise exclusive-or of its
neighbor labels, with zero reserved for a missing neighbor.
Toggling an edge takes two updates. Knowing the previous
label recovers the next one in constant time.

\subsection{Indexing the uniform path space}
\label{sec:index}
For the uniform law of this paper one must sample across
all endpoint pairs with their correct multiplicities. The
implementation in \texttt{routes.py} assigns every undirected
path an integer in $[0,H_m(n))$. It also accepts deleted
vertices or an unordered pair of prescribed endpoints.

Order the two outgoing indicators at each vertex
lexicographically, first the edge to the next column and then
the edge to the next row. A complete legal word in these
indicators encodes an edge set. Two different transitions at
the same state retain different outgoing indicators, so the
word can be recovered from the visited states. For a state $s$
just before vertex $t$ let $C_t(s)$ count accepting suffixes.
With $N$ grid sites, initialize $C_{N+1}$ to the indicator
of the empty final state and use
\[
 C_t(s)=\sum_{e\text{ allowed at }(t,s)}
 C_{t+1}(\delta_t(s,e)),
\]
where $\delta_t$ is the local update. At a deleted site no
incident edge is allowed. Leading and trailing deleted sites
can be skipped. The last occupied site must clear the frontier.

For encoding, add the suffix counts of all smaller choices
at each step along the input word. For decoding, subtract these
counts until the residual lies in the chosen interval.
Induction on suffix length proves the two maps are inverse.
In particular, either traversal direction gives the same
index. A uniform integer can be generated with unbiased bits
by drawing $\lceil\log_2 H_m(n)\rceil$ bits and rejecting
values outside the index range. On $R(3,16)$ the code uses
19 bits, with acceptance probability $485822/524288$ per draw.

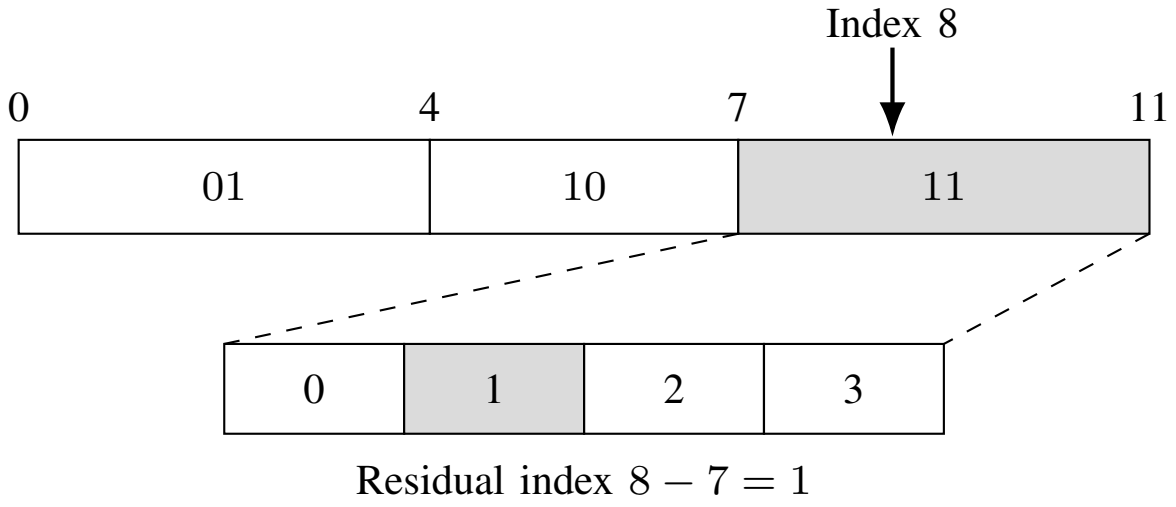
\begin{figure}[t]
\centering
\begin{tikzpicture}[x=.68cm,y=.54cm,font=\footnotesize]
\foreach \x/\w/\shade/\sym in {0/4/0/01,4/3/0/10,7/4/14/11}{
 \fill[black!\shade] (\x,0) rectangle ++(\w,1.15);
 \draw (\x,0) rectangle ++(\w,1.15);
 \node at (\x+\w/2,.575) {$\sym$};
}
\foreach \x in {0,4,7,11}{\node[above] at (\x,1.15) {\x};}
\draw[black,thick,-{Latex}] (8.5,2.28)--(8.5,1.18);
\node[black,above] at (8.5,2.18) {Index 8};
\draw[black,dashed] (7,0)--(2,-1.35) (11,0)--(9,-1.35);
\foreach \x/\i in {2/0,3.75/1,5.5/2,7.25/3}{
 \ifnum\i=1
 \fill[black!14] (\x,-1.35) rectangle ++(1.75,-1.1);
 \fi
 \draw[black] (\x,-1.35) rectangle ++(1.75,-1.1);
 \node at (\x+.875,-1.9) {\i};
}
\node[below,black] at (5.5,-2.6) {Residual index $8-7=1$};
\end{tikzpicture}
\caption{An illustrative decoding step. Three legal choices have
four, three, and four completions. The selected interval starts
at seven. The residual is the index within that interval.}
\label{fig:index}
\end{figure}

\emph{Storage.}
For a block length $b$, store forward reachable sets at
boundaries $1,1+b,\ldots$. In reverse order, regenerate
the internal reachable sets of a block and compute its suffix
counts from the next boundary. Replace its first boundary set
by the positive suffix counts there. For each rank or unrank
query reconstruct one block at a time. Starting from the
positive subset suffices because no accepting word passes
through a discarded state. This requires
$O(S(b+N/b))$ state records, minimized in order by
$b=\lfloor\sqrt N\rfloor$. Each phase processes each site
a bounded number of times, with the same asymptotic state
operation count as one sweep. This bound excludes the output
and distinguishes count records from bits of storage.

\subsection{Endpoint and edge statistics in one sweep}

\input{figures/profile}

For a uniformly chosen path, endpoint frequencies and edge
inclusion probabilities can be computed without sampling.
At each vertex let $f(s)$ count prefixes arriving at cut
state $s$ and $g(t)$ count accepting suffixes after the
vertex at state $t$. A particular transition from $s$ to
$t$ carries $f(s)g(t)$ complete paths. Add this product to
the endpoint total for a degree-one transition and to each
outgoing edge used. Exactly one transition decides each
edge. Dividing by the path count gives the marginals.
With the suffix checkpoints of Section~\ref{sec:solver},
the calculation takes $O(mnwS)$ state work and
$O(\sqrt{mn}S+mn)$ records.

For all pair counts, additionally split the one-endpoint
prefix counts by first endpoint. This status is determined
by the number of singletons in the state. On introducing
the second endpoint, multiply each tagged prefix count by
the common suffix count and add to the corresponding pair.
At most $mn$ tags per state give an $O((mn)^2wS)$ bound.
On $R(8,8)$ we obtain $3\,023\,313\,284$ paths.
A corner is an endpoint in $180\,160\,012$ of them,
about $5.96\%$, compared with $1.57\%$ at a neighboring
vertex (Fig.~\ref{fig:profile}).

\begin{table}[t]
\caption{Three-row counts and dependence}
\label{tab:counts}
\centering
\begin{tabular}{rrrrr}
\toprule
$n$ & $H_3(n)$ & $\#E$ & TV distance & $I(X;Y)$ (bits)\\
\midrule
8 & 1\,578 & 88 & 0.22813 & 0.55480\\
9 & 3\,190 & 0 & 0.17746 & 0.10694\\
16 & 485\,822 & 2\,944 & 0.02671 & 0.09164\\
17 & 972\,414 & 0 & 0.01944 & 0.01498\\
24 & 126\,655\,486 & 71\,680 & 0.00245 & 0.01112\\
25 & 253\,327\,358 & 0 & 0.00175 & 0.00157\\
\bottomrule
\end{tabular}
\end{table}

\subsection{Checks and reproducibility}
For Table~\ref{tab:counts} and Fig.~\ref{fig:mi},
\texttt{information.py} uses integer counts, numerical logarithms
and one minus the overlap with the limiting law for TV distance.

The script \texttt{strip.py} checks the formula against the frontier
algorithm on all $12\,600$ unordered pairs for lengths 1 through
20. The scripts \texttt{aggregate.py} and \texttt{spectral.py}
check the polynomial and root certificates exactly. Unit tests
check rank decoding and compare counts against exhaustive search,
including all nonempty induced subgraphs of $R(3,3)$.

Lean~4 checks the transfer identities, corner formula, totals
and exceptional counts at $n=16$, and Fig.~\ref{fig:paths}.
From the 13-state transfer, \texttt{Counts.lean} proves
Corollary~\ref{cor:three}. Lean verifies the nine marked counts
for all $n\ge6$ and the remaining maximum at $n=16$.
\texttt{Validator.lean} proves soundness of the path and cycle
checker on induced grids. Lean also checks the power inequalities underlying
Table~\ref{tab:sectors} and the input graph certificates through
width eight. It verifies the alternating charge identity for
arbitrary column height, the odd-circumference balance rule, and both directions of the local
interval decoding rule. The graph construction, combinatorial interpretation
and asymptotic proofs remain outside the formalization.

\section{Discussion}
A rare shared bit controls dependence on three rows of even
length. On four rows the shared location carries a growing number
of bits. The same rare-color mechanism persists
on odd widths through fifteen. Extending the sharp rate requires
control of the nonleading spectrum.
The parity rule holds through nineteen rows. At every width
Theorem~\ref{thm:balance} identifies a primitive component
and eliminates all balanced competitors. For $m\ge3$ we conjecture $\lambda_0>\lambda_1$ and
$\lambda_{d\bmod 2}>\lambda_d$ whenever $2\le d\le\lfloor m/2\rfloor$. This is the remaining
spectral comparison needed to apply Theorem~\ref{thm:criterion}
at arbitrary width. Deleted vertices fall outside these strip
results, although the frontier algorithms still apply.

\bibliographystyle{IEEEtran}
\bibliography{references}
\end{document}